\documentclass[10pt, a4paper, reqno]{amsart}

\usepackage{fullpage}

\usepackage{zref-clever}
\zcsetup{cap=true}

\usepackage{mathtools}

\usepackage{enumitem}
\RequirePackage[bookmarksopen=true, urlcolor=blue!80!black,colorlinks, linkcolor=green!50!black,citecolor=red!70!black]{hyperref}
\usepackage{amsthm,amsfonts,amssymb,euscript,mathrsfs,tikz,float}
\usepackage{bbm}
\usepackage{accents}
	
\usepackage[capitalise,nameinlink]{cleveref}

\usepackage{color}
\usepackage{xcolor}

\theoremstyle{plain}

\newtheorem{lemma}{Lemma}[section]
\newtheorem{theorem}{Theorem}[section]
\newtheorem{proposition}{Proposition}[section]

\newtheorem{corollary}{Corollary}[section]

\newtheorem{remark}{Remark}[section]
\numberwithin{equation}{section}

\usepackage{stmaryrd}
\date{}

\renewcommand{\d}{\mathrm{d}}
\newcommand{\R}{\mathrm{R}}
\newcommand{\Q}{\mathrm{Q}}
\renewcommand{\S}{\mathrm{S}}

\newcommand{\ffi}{\varphi}

\newcommand{\e}{\varepsilon}
\newcommand{\dr}{\partial}
\newcommand{\tdr}{\underline{\partial}}

\renewcommand{\div}{\mathrm{div}}

\newcommand{\tr}{\mathrm{tr}}
\newcommand{\T}{\mathrm{T}}

\renewcommand{\L}{\mathrm{L}}
\newcommand{\NL}{\mathrm{NL}}

\newcommand{\half}{\frac{1}{2}}

\newcommand{\F}{\mathcal{F}}

\newcommand{\B}{\mathcal{B}}
\newcommand{\BB}{\mathbf{B}}

\renewcommand{\a}{\alpha}
\renewcommand{\b}{\beta}
\newcommand{\si}{\sigma}

\newcommand{\nab}{\nabla}

\newcommand{\ga}{\gamma}
\newcommand{\Ga}{\Gamma}
\newcommand{\ka}{\kappa}
\renewcommand{\th}{\theta}
\newcommand{\De}{\Delta}

\newcommand{\de}{\delta}

\newcommand{\GO}[1]{O\left(#1\right)}

\renewcommand{\l}{\left\|}
\renewcommand{\r}{\right\|}
\newcommand{\enstq}[2]{\left\{#1~\middle|~#2\right\}} 
\newcommand{\saut}{\par\leavevmode\par}
\newcommand{\pth}[1]{\left(#1\right)}
\newcommand{\bra}[1]{\left[#1\right]}
\newcommand{\abs}[1]{\left|#1\right|}
\newcommand{\ps}[1]{\left\langle#1\right\rangle}
\newcommand{\wt}[1]{\widetilde{#1}}
\newcommand{\wh}[1]{\widehat{#1}}

\DeclareFontFamily{U}{mathx}{\hyphenchar\font45}
\DeclareFontShape{U}{mathx}{m}{n}{
      <5> <6> <7> <8> <9> <10>
      <10.95> <12> <14.4> <17.28> <20.74> <24.88>
      mathx10
      }{}
\DeclareSymbolFont{mathx}{U}{mathx}{m}{n}
\DeclareFontSubstitution{U}{mathx}{m}{n}
\DeclareMathAccent{\widecheck}{0}{mathx}{"71}

\newcommand{\tF}{{F} \mkern-11mu /\,}

\newcommand{\tg}{{g} \mkern-9mu /}

\newcommand{\Ric}{\mathrm{Ric}}

\renewcommand{\L}{\mathrm{L}}

\newcommand{\Hess}{\mathrm{Hess}}

\newcommand{\dVol}{\mathrm{dVol}}

\newcommand{\Om}{\Omega}

\title{Local flexibility of Scalar curvature and applications}

 \author{Arthur Touati}
 \address{CNRS \& Institut de Mathématiques de Bordeaux, Université de Bordeaux, France (\href{mailto:arthur.touati@math.u-bordeaux.fr}{arthur.touati@math.u-bordeaux.fr})}
 \author{Jingbo Wan}
 \address{Laboratoire Jacques-Louis Lions, Sorbonne Universit\'e, France (\href{mailto:jingbo.wan@sorbonne-universite.fr}{jingbo.wan@sorbonne-universite.fr})}

\begin{document}


\begin{abstract}
    We show that on any Riemannian manifold $M$ of dimension $d\geq 3$ without boundary, any metric $g_0$ with $\R(g_0)>\ka$ can be locally approximated in the $C^0$ topology by metrics $g_\e$ satisfying $\R(g_\e)=(1-\chi^2)\R(g_0) + \chi^2 \ka$, where $\chi$ is smooth and compactly supported and where $\R(g)$ denotes the scalar curvature. The proof relies on the construction of an arbitrarily precise oscillating ansatz relying on the nonlinear structure of $\R(g)$. The error produced is then corrected by a local deformation procedure \textit{à la} Corvino where scalar curvature is linearized at the oscillating ansatz. Crucially, the oscillations in the Ricci tensor open a spectral gap, making the deformation obstruction-free. We then provide two applications: a global and completeness-preserving Riemannian equivalent of  Burnett's conjecture, and a localized version of Kazdan-Warner dichotomy.
\end{abstract}

\maketitle

\tableofcontents

\section{Introduction}

\subsection{Main result}

The main result of this article is the following local $C^0$-flexibility result for the scalar curvature $\R(g)$ of Riemannian metrics.

\begin{theorem}\label{thm:local}
Let $M$ be a connected manifold of dimension $d\geq3$ without boundary. Consider $B'\Subset B\subset M$ two relatively compact balls and $\chi$ a smooth cutoff of the form
\begin{equation*}
    \chi = \left\{ \begin{aligned}
        e^{-\frac{1}{\de}} & , \quad \text{if $\de>0$,}
        \\ 0 & , \quad \text{if $\de =0$,}
    \end{aligned} \right.
\end{equation*}
where $\de\in C^\infty_c(B)$ satisfies $0\leq \de \leq 1$ and $\de_{|\overline{B'}}>0$. For every Riemannian metric $g_0$ on $M$ and smooth scalar function $\ka$ with $\R(g_0)>\ka$ on $\overline{B}$ and for every $\e>0$, there exists a smooth Riemannian metric $g_\e$ on $M$ satisfying
\begin{align*}
    \R(g_\e) - \R(g_0) & =   - \chi^2 \pth{\R(g_0)-\ka},
    \\ \l g_\e-g_0 \r_{C^0(B)} & \leq\e,
    \\ g_\e & =g_0\quad\text{on }M\setminus B,
\end{align*}
where the $C^0$ norm is defined with respect to $g_0$.
\end{theorem}

In particular, \zcref{thm:local} allows us to prescribe the scalar curvature $\ka$ exactly on $B'$ by an arbitrarily small $C^0$-perturbation of $g_0$ localized in $B$, while keeping the scalar curvature between $\ka$ and $\R(g_0)$ throughout $B$. Indeed, choosing $\de\equiv1$ on $\overline{B'}$ and replacing $\ka$ by $\R(g_0)-e^2(\R(g_0)-\ka)$ in \zcref{thm:local}, we obtain
\begin{align*}
    \R(g_\e)=\ka\quad\text{on }B',\qquad \ka\leq\R(g_\e)\leq\R(g_0)\quad\text{on }B.
\end{align*}
This theorem is motivated by two main applications: the Riemannian reverse Burnett conjecture and the local Kazdan-Warner dichotomy, discussed respectively in \zcref{section intro Burnett} and \zcref{section intro KW}. In \zcref{section sketch main thm} we give a detailed sketch of the proof of \zcref{thm:local}, which occupies \zcref{section approximate solution}, \zcref{section local deformation} and \zcref{section nonlinear deformation} of this article.

\subsection{Application to the Riemannian reverse Burnett conjecture}\label{section intro Burnett}

Our first application of \zcref{thm:local} is a Riemannian version of the so-called reverse Burnett conjecture originating in mathematical general relativity. In order to state it in the most compact form, we introduce notations inspired by \cite{jingbo}: for $M$ as in \zcref{thm:local} and $\ka$ any smooth function on $M$ we define
\begin{align*}
    \mathcal{M}_{=\ka}(M) & \vcentcolon = \enstq{\text{$g$ smooth Riemannian metric on $M$}}{ \R(g) = \ka},
    \\ \mathcal{M}_{\geq \ka}(M) & \vcentcolon = \enstq{\text{$g$ smooth Riemannian metric on $M$}}{ \R(g) \geq \ka},
\end{align*}
and
\begin{align*}
    \mathcal{M}_{\mathrm{complete},=\ka}(M) & \vcentcolon = \enstq{g\in\mathcal{M}_{=\ka}(M)}{ \text{$g$ is complete}},
    \\ \mathcal{M}_{\mathrm{complete},\geq \ka}(M) & \vcentcolon = \enstq{g\in\mathcal{M}_{\geq\ka}(M)}{ \text{$g$ is complete}},
\end{align*}
In \cite{gromov}, Gromov proves that $\mathcal{M}_{\geq \ka}(M)$ is closed for the $C^0_{\mathrm{loc}}$ topology, a result that has been reproved using the Ricci flow in \cite{bamler}. Thanks to \zcref{thm:local}, we obtain the following result, proved in \zcref{section proof burnett}.

\begin{theorem}\label{thm:burnett}
    Let $M$ be a connected manifold of dimension $d\geq3$ without boundary and $\ka$ any smooth function on $M$. In the global $C^0$ topology on $M$, we have
    \begin{align}
        \overline{\mathcal{M}_{=\ka}(M)}^{\; C^0} & = \mathcal{M}_{\geq \ka}(M), \label{density 1}
    \end{align}
    and
    \begin{align}
        \overline{\mathcal{M}_{\mathrm{complete},=\ka}(M)}^{\; C^0} & = \mathcal{M}_{\mathrm{complete},\geq \ka}(M). \label{density 2}
    \end{align}
\end{theorem}

It will be clear from the proof that the sequence $(g_\e)_{0<\e\ll 1}$ constructed in \zcref{thm:local} will have the additional property of being $C^1_{\mathrm{loc}}$ bounded. By simple interpolation, this implies in particular that \eqref{density 1}-\eqref{density 2} also hold with $C^0(M)$ replaced by $C^{0,\a}(M)$ for any $0<\a<1$. Note that this result is sharp, in the sense that if $(g_\e)_{0<\e\ll 1}$ converges to $g_0$ in $C^1$ topology and satisfies $\R(g_\e)=\ka$, then $\R(g_0)=\ka$ (see the sharpness statement in \cite[Theorem 1.2]{jingbo}). Moreover, the statement \eqref{density 2} on complete metrics is ultimately due to the local nature of \zcref{thm:local}.

\subsubsection{Motivations and background literature}

In addition to giving a sort of converse to Gromov's result, \zcref{thm:burnett} fits into a line of research demonstrating the flexibility of the various notions of curvature in Riemannian geometry. In \cite{Lohkamp95}, Lohkamp proves the $C^0$-density of the set of metrics with $\R(g)<a$ (for $a$ any smooth function) in the set of all metrics. In \cite{lohkamp99}, he strengthens his result by showing that, in the local setting of \zcref{thm:local}, one can obtain $\ka - \e \leq \R(g_\e) \leq \ka$ (reproved in \cite{mélanie}). Finally, the second author obtained in \cite{jingbo} the first scalar curvature flexibility result with exact prescription, leading to \eqref{density 1}, though with restrictions on $M$ and $\ka$ due to the method employed. The global $C^0$ approximation with preservation of completeness was obtained for constant $\ka<0$ by the second author~\cite[Section~5]{jingbo} and for $\ka\equiv0$ in~\cite[Theorem~1.1]{ChenMa}. Our \zcref{thm:burnett} extends these results to arbitrary smooth functions $\ka$, without any restriction on their sign or growth at infinity. As illustrated by \zcref{rmk:KWthm1.4} and 
\zcref{cor:smallvol} below, we expect this level of generality to have further applications to the geometry of noncompact manifolds with or without completeness assumptions.

\saut
In mathematical general relativity, Burnett's conjecture from \cite{burnett} states that the set of massless kinetic spacetimes is precisely the closure of the set of vacuum spacetimes for the $C^0_{\mathrm{loc}}$ convergence together with weak $W^{1,\infty}_{\mathrm{loc}}$ convergence. To date, Burnett's conjecture has generated a substantial literature and has been proved in various settings, we refer the reader to the reviews \cite{HuneauLuk:review,touati:review} for a presentation of this literature. As it is well-known (see \cite[Chapter 6]{CB:book} for instance), the scalar curvature prescription problem is a particular instance of the so-called Einstein constraint equations, which geometric initial data must satisfy in the Cauchy formulation of general relativity. In view of this and Burnett's conjecture, Huneau and Luk ask in \cite[Conjecture 8.10]{HuneauLuk:review} whether every metric of nonnegative scalar curvature is a $C^0_{\mathrm{loc}}$ limit of scalar-flat metrics. This conjecture has been fully proved in \cite{jingbo}, and \zcref{thm:burnett} extends it to arbitrary $\ka$ and to uniform $C^0$ topology, thus allowing for a preservation of completeness.

\begin{remark}\label{rmk:KWthm1.4}
    In view of \cite[Theorem 1.2]{GrosseSlides}, our result \eqref{density 1} gives a direct proof of a conjecture by Kazdan and Warner in \cite{KWJDG} (stated below their Theorem 1.4) saying that on open manifolds of dimension $d\geq 3$, every smooth function is the scalar curvature of some smooth Riemannian metric.
\end{remark}

\subsubsection{Prescribed scalar curvature and arbitrarily small volume}

The following simple, yet somewhat counterintuitive, consequence of \eqref{density 2} illustrates the strength of the global $C^0$ approximation in \zcref{thm:burnett} which preserves completeness.

\begin{corollary}\label{cor:smallvol}
    Let $d\geq3$. For every smooth function $\ka$ on $\mathbb R^d$ and every $\nu>0$, there exists a smooth complete Riemannian metric $g$ on $\mathbb R^d$ satisfying
\[
    \R(g)=\ka,\qquad \operatorname{Vol}_g(\mathbb R^d)<\nu.
\]
\end{corollary}
\begin{proof}
We begin by considering the horn-like metric 
\begin{align*}
h=\d r^2+\frac{r^2}{(1+r^2)^2}g_{\mathbb S^{d-1}},
\end{align*}
on $\mathbb R^d$. A direct calculation shows that $h$ is complete, has finite volume $\operatorname{Vol}_h(\mathbb R^d)<\infty$, and satisfies $\R(h)\geq(d-1)(1+r^2)$. In particular, $\R(h)(x)\longrightarrow+\infty$ as $|x|\to+\infty$, so after a suitable reparametrization in the radial direction, we may arrange for $\R(h)\geq\ka$ outside some compact set\footnote{Indeed, choose an increasing diffeomorphism $\lambda:[0,\infty)\to[0,\infty)$, equal to the identity near zero, such that $(d-1)(1+\lambda(j)^2)\geq\max_{|x|\leq j+1}\ka(x)$ for every integer $j\geq1$. Then $\Phi(r\omega)=\lambda(r)\omega$ in polar coordinate satisfies $\R(\Phi^*h)(x)=\R(h)(\Phi(x))\geq\ka(x)$ for $|x|\geq1$.}, hence $\sup_{\mathbb R^d}\frac{\ka}{\R(h)}<\infty$. Choosing the rescaling $\de>0$ sufficiently small so that
\[
    \de^{-2}>\max\left\{\sup_{\mathbb R^d}\frac{\ka}{\R(h)},\,2\left(\frac{\operatorname{Vol}_h(\mathbb R^d)}{\nu}\right)^{\frac{2}{d}}\right\},
\]
we obtain
\[
    \R(\de^2h)=\de^{-2}\R(h)\geq\ka,\qquad
    \operatorname{Vol}_{\de^2h}(\mathbb R^d)=\de^d\operatorname{Vol}_h(\mathbb R^d)<2^{-\frac{d}{2}}\nu.
\]
Finally, applying \eqref{density 2} yields a complete metric $g$ with $\R(g)=\ka$ and close to $\de^2 h$ in global $C^0$ topology. The latter implies in particular $g\leq 2\de^2h$, so that $\operatorname{Vol}_g(\mathbb R^d)<\nu$.
\end{proof}

\subsection{Application to a local Kazdan-Warner dichotomy}\label{section intro KW}

Our second application of \zcref{thm:local} concerns the prescription of scalar curvature by compactly supported deformations of a metric of constant scalar curvature. We prove the following local Kazdan--Warner dichotomy in \zcref{section proof KW}.

\begin{theorem}\label{thm:KW}
Let $(M,g_0)$ be a Riemannian manifold without boundary of dimension $d\geq3$, let $c\in\mathbb{R}$ and assume $\R(g_0)\equiv c$ on an open ball $B\subset M$. Given $f\in C_c^\infty(B)$, consider the problem of finding a smooth metric $\wh g$ satisfying
\begin{equation}\label{prescription}
    \R(\wh g) = c + f,\qquad \mathrm{supp}(\wh g-g_0)\Subset B.
\end{equation}
Then exactly one of the following holds.
\begin{itemize}
    \item[(i)] \textit{Flexible case:} \eqref{prescription} is solvable for every $f\in C_c^\infty(B)$.
    \item[(ii)] \textit{Rigid case:} \eqref{prescription} is solvable if and only if $f\equiv0$ or $\min_B f<0$.
\end{itemize}
In particular, solvability of~\eqref{prescription} for a single nonzero $f\geq0$ implies~(i).
\end{theorem}

Even when restricted to the standard Euclidean space, Hyperbolic space or sphere, this local Kazdan-Warner dichotomy appears to be new and interesting as in the following corollary.

\begin{corollary}\label{cor:space-forms}
Let $M=\mathbb R^d$, $\mathbb H^d$ or $\mathbb S^d$, $d\geq3$, equipped with its standard metric $g_0$.
\begin{itemize}
    \item[(i)] If $B$ is a Euclidean ball, \eqref{prescription} is solvable if and only if $f\equiv0$ or $\min_B f<0$.
    \item[(ii)] If $B$ is a hyperbolic ball, \eqref{prescription} is solvable if and only if $f\equiv0$ or $\min_B f<0$.
    \item[(iii)] If $B$ is the open round hemisphere, \eqref{prescription} is solvable for every $f\in C_c^\infty(B)$.
\end{itemize}
\end{corollary}
\begin{proof}
Positive mass theorem rigidity results for Euclidean space and hyperbolic space imply that any solution of~\eqref{prescription} with $f\geq0$ must satisfy $f\equiv0$ (see~\cite{SY,Witten},~\cite{MinOo},~\cite[Theorems~1.2 and~2.1]{Bre}). Therefore, the Euclidean and hyperbolic balls cannot belong to the flexible case of \zcref{thm:KW} and have to belong to the rigid one. Moreover, the metric in~\cite[Theorem~7]{BMN} agrees with the round metric near the equator and realizes a nonzero $f\geq0$, so that the open round hemisphere cannot belong to the rigid case of \zcref{thm:KW} and has to belong to the flexible one. 
\end{proof}

\subsubsection{Motivations and background literature}

\zcref{thm:KW} is motivated by the famous Kazdan-Warner classification, see~\cite[Theorem~6.4]{KWAnn} and~\cite[Theorem~7.11]{KazdanLectures}. If $M$ is a closed connected manifold of dimension $d\geq3$, this classification gives the following dichotomy for the solvability of the equation $\R(g)=\ka$:
\begin{itemize}
    \item[(i)] If $\R(g)=\ka$ is solvable for some nonzero $\ka\geq0$, then it is solvable for every $\ka\in C^\infty(M)$.
    \item[(ii)] Otherwise, for $\ka\in C^\infty(M)$ with $\ka\not\equiv0$, $\R(g)=\ka$ is solvable if and only if $\min_M\ka<0$.
\end{itemize}
Case~(ii) splits further according to whether $M$ admits a scalar-flat metric, giving the usual trichotomy. \zcref{thm:KW} thus provides a localization of the Kazdan-Warner dichotomy, where the goal is now to prescribe the \emph{change} $f=\R(\wh g)-\R(g_0)$ on $B$, so that $f\equiv0$ is always realized by $g_0$, in the case where the background $g_0$ has constant scalar curvature. Observe that for closed $M$, there exists a metric with positive scalar curvature if and only if $\R(g)=\ka$ is solvable for some nonzero $\ka\geq0$. The corresponding question in \zcref{thm:KW} is whether a deformation of $g_0$ compactly supported in $B$ can increase the scalar curvature somewhere without decreasing it elsewhere.

\saut
\zcref{cor:space-forms} gives the direct application of \zcref{thm:KW} to the space forms. As already discussed in its proof, the rigidity statement in the positive mass theorem~\cite{SY,Witten} and its hyperbolic analogue due to Min-Oo~\cite{MinOo} give a negative answer for Euclidean and hyperbolic balls, respectively, to the above question. On the round hemisphere, the counterexample of Brendle, Marques and Neves~\cite[Theorem~7]{BMN} to Min-Oo's conjecture provides precisely such a deformation. By \zcref{thm:KW}, this failure of rigidity implies full flexibility for~\eqref{prescription} on the round hemisphere, thus strenghtening the failure of Min-Oo's conjecture.

\subsection{Sketch of proof of the main result}\label{section sketch main thm}

We now describe the proof of \zcref{thm:local}, which can be divided into two steps:
\begin{enumerate}
    \item Construct an approximate solution to this local prescription problem, i.e. a metric $g_\e$ being $C^0$-close to $g_0$, coinciding with $g_0$ outside of $\mathrm{supp}(\chi)$, and such that $\R(g_\e)-\wh{\ka}$ is small, where we define
    \begin{align}\label{definition of kappa hat}
        \wh{\ka} \vcentcolon = \R(g_0) - \chi^2(\R(g_0) - \ka),
    \end{align}
    This step is performed in \zcref{section approximate solution}.
    \item Promote $g_{\e}$ to an exact solution to the local prescription problem, i.e. construct a small and smooth symmetric 2-tensor $h_\e$ vanishing outside of $B$ such that $\R(g_\e+ h_\e)-\wh{\ka}\equiv 0$. This step is performed in \zcref{section local deformation} and \zcref{section nonlinear deformation}.
\end{enumerate}
In \zcref{section intro approximate} and \zcref{section intro exact} below, we give further details on these two steps and compare our constructions to the relevant literature.

\subsubsection{Nonlinear backreaction}\label{section intro approximate}

Our approximate solution $g_\e$ is defined via a high-frequency oscillating ansatz, very much in the spirit of convex integration iterative schemes originating in \cite{nash}. High-frequency oscillating metrics have been first considered in the Lorentzian case in \cite{CB69}, and play a central role in works on Burnett's reverse conjecture \cite{HuneauLuk:vlasov,touati:dusts}. The common mechanism in these works is nonlinear backreaction: small-scale inhomogeneities, described by high-frequency oscillations, can have a coarse-grained effect through nonlinear interactions. In \cite{nash}, this effect is used to approximate short embeddings by isometric ones, while in general relativity it is used to approximate kinetic spacetimes by vacuum ones. In the present work, it is used to go from $\R(g_0)-\wh{\ka}\geq 0$ to $\R(g_\e)-\wh{\ka}$ small.

\saut
To describe this mechanism in the context of the scalar curvature, consider a background metric $g_0$, a scalar function $\ffi$ with $\d\ffi\neq0$, a symmetric 2-tensor $A$ and form a high-frequency oscillating metric $g_\e = g_0 + \e \cos\pth{ \frac{\ffi}{\e} } A$. Because of the oscillation and the scaling, first and second order derivatives of $g_\e$ are respectively of order $\e^0$ and $\e^{-1}$. Therefore, when computing $\R(g_\e)$, the main contribution of the second order quasilinear terms $g_\e^{-1}g_\e^{-1}\dr^2 g_\e$ is to produce an oscillating $\e^{-1}$ term, while the quadratic first order semilinear terms $g_\e^{-1}g_\e^{-1}g_\e^{-1}\dr g_\e\dr g_\e$ produce a resonant $\e^0$ term\footnote{In practice, the quasilinear term $g_\e^{-1}g_\e^{-1}\dr^2 g_\e$ also contributes to the resonant $\e^0$ term, see \zcref{section quasilinear terms}.}. More precisely, a lengthy computation gives
\begin{equation}\label{rough curvature}
\begin{aligned}
    \R(g_\e) - \wh{\ka} & = \frac{1}{\e}\cos\pth{\frac{\ffi}{\e}} \mathcal{P}_\ffi(A) + \R(g_0) - \wh{\ka} -  \mathcal{B}_\ffi(A) 
    \\&\quad + \sin\pth{\frac{\ffi}{\e}}\mathcal{Q}^{(1)}_\ffi(A) + \cos\pth{\frac{2\ffi}{\e}}\mathcal{Q}^{(2)}_\ffi(A) + \GO{\e},
\end{aligned}
\end{equation}
where, in reference to their Lorentzian counterpart in \cite{CB69}, $\mathcal{P}_\ffi(A)$ and $\mathcal{B}_\ffi(A)$ can be respectively called \textit{polarization} and \textit{backreaction} terms. They are given by
\begin{align*}
    \mathcal{P}_\ffi(A) & =  |\d \ffi|_{g_0}^2\tr_{g_0} A - A\pth{\nab_{g_0}\ffi,\nab_{g_0}\ffi},
    \\ \mathcal{B}_\ffi(A) & = \frac{1}{8}|\d \ffi|_{g_0}^2 |A|_{g_0}^2 + \frac{1}{8} \pth{\tr_{g_0} A + \frac{1}{|\d \ffi|^2_{g_0}}A\pth{\nab_{g_0}\ffi,\nab_{g_0}\ffi} } \mathcal{P}_\ffi(A)  .
\end{align*}
The key nonlinear structure in the scalar curvature operator can be thus described as follows: when restricted to the kernel of the polarization linear operator $\mathcal{P}_\ffi$, the backreaction quadratic operator 
\begin{align}\label{restricted backreaction operator}
\mathcal{B}_{\ffi}\,_{\hspace{-1mm}\big|\mathrm{ker} \pth{\mathcal{P}_\ffi} }(A) = \frac{1}{8}|\d \ffi|_{g_0}^2 |A|_{g_0}^2
\end{align}
is nonnegative. 

\begin{remark}
    The similarity with convex integration is striking since \eqref{restricted backreaction operator} is the squared-amplitude operator also found in the isometric embedding equation or the Euler equation (see the review \cite{delellis} for instance). The singularity of curvature-related equations precisely lies in the second order terms, requiring the restriction to a linear subspace in order to uncover a sign. Another instance of this can be found in \cite[Equation (3.17)]{touati:one-dust}.
\end{remark}

Concretely, one can choose $A$ such that $\mathcal{P}_\ffi(A) = 0$ and $\mathcal{B}_\ffi(A) = \R(g_0) - \wh{\ka} $. As already noticed in \cite{CB69}, a $\e^2$ term orthogonal to the kernel of $\mathcal{P}_\ffi$ can be added to $g_\e$ to absorb $\mathcal{Q}^{(i)}_\ffi(A)$ from \eqref{rough curvature}. At this stage, \eqref{rough curvature} reads $\R(g_\e) - \wh{\ka}=\GO{\e}$ and one already recovers the approximate scalar curvature results of \cite{lohkamp99,mélanie} or of \cite[Proposition 3.3]{jingbo}, see also \cite[Appendix B]{touati:dusts} for a similar construction on the full Einstein constraint equations. The novelty in the present article is the systematic construction of an \textit{arbitrarily precise high-frequency ansatz}, i.e. a family $(g_{\e,n})_{0<\e\ll 1, n\in\mathbb{N}}$ such that all terms of order $\e^{q}$ for $-1\leq q\leq n$ in $\R(g_{\e,n})-\wh{\ka}$ vanish. To achieve this, we explicitly construct $g_{\e,n}$ by adding oscillations up to order $n+2$ and solve a triangular hierarchy of relations to finally obtain $\R(g_{\e,n}) - \wh{\ka}$ of size $\e^{n+1}$. We refer the reader to \zcref{prop R(gla)} for the construction of $g_{\e,n}$.

\begin{remark}
In \cite{Lohkamp95}, a stronger flexibility result for the Ricci tensor is proved, and one could wonder if high-frequency metrics as discussed here might be used to reprove or strengthen this result. It doesn't seem possible because of the following fact: when computing $\Ric(g_\e)$, the backreaction quadratic operator obtained identically vanishes when restricted to the kernel of the polarization linear operator.
\end{remark}

\subsubsection{Obstruction-free deformation}\label{section intro exact}

We now explain how we construct a smooth and localized symmetric 2-tensor $h_{\e}$ such that $\R(g_{\e,n} + h_\e) - \wh{\ka}\equiv 0$, where $g_{\e,n}$ is the high-frequency ansatz constructed above and is such that $\R(g_{\e,n}) - \wh{\ka}$ is of size $\e^{n+1}$ and compactly supported in $B$. The requirement that $h_\e$ be localized in $B$ forbids us to rely on conformal change of metrics, as done in \cite{jingbo} or \cite{touati:constraint} in the case of the Einstein constraint equations. Indeed, conformal changes of a metric $g$ are known to lead to elliptic equations based on the Laplace-Beltrami operator $\De_g$ (see \cite{KWAnn} for instance). Inverting $\De_g$ is not always possible (leading to the restrictions in \cite{jingbo}), and when it is invertible it leads to non-localized deformations. Working locally allows us to avoid global restrictions on the conformal class and the spectrum of the linearized conformal operator presented in \cite{jingbo}. We thus rely on the \textit{local deformation theory for the scalar curvature} pioneered in \cite{corvino}, itself a localized extension of \cite{fischer}, and which has been extended to the Einstein constraint equations in \cite{corvino-schoen,chrusciel-delay}.

\saut
The article \cite{corvino} relies on the linearized scalar curvature operator at a given metric $g$, denoted $\L_g$. Obstructions to inverting $\L_g$ are functions $f$ in the kernel of the adjoint problem, i.e. such that $\L_g^\star(f)=0$. This operator reads
\begin{align}\label{Lstar intro}
    \L_g^\star(f) & = \Hess_g(f) - (\De_g f)g - f \Ric(g),
\end{align}
and is thus an overdetermined and elliptic operator. These features have several striking consequences, summarized in \cite[Section 2]{corvino}. Moreover, \cite[Theorem 1]{corvino} says that having $\ker\pth{ \L_g^\star}$ trivial allows for a local deformation theory for the scalar curvature performed in weighted Sobolev and Hölder spaces designed to ensure smoothness through the boundary, with no need of boundary conditions.

\saut
The crucial realization of the present article is that oscillating metrics such as $g_{\e,n}$ are such that $\ker\pth{ \L_{g_{\e,n}}^\star}$ is trivial in the high-frequency limit $\e\to 0$, even though nothing is assumed on $\ker\pth{ \L_{g_0}^\star}$. This is all due to the zeroth order term in \eqref{Lstar intro}, which for $g=g_{\e,n}$ becomes\footnote{In the vocabulary of \zcref{section intro approximate}, this is the polarization operator of the Ricci tensor.}
\begin{align}\label{intro calcul ricci}
    -f \Ric(g_{\e,n}) & = \frac{1}{\e}\cos\pth{\frac{\ffi}{\e}} f V + \GO{\e^0},
\end{align}
where $V$ is a non-zero tensorial potential\footnote{This computation is performed with $g_{\e,n}=g_0+\e\cos\pth{\frac{\ffi}{\e}} A  + \GO{\e^2}$, and $V$ depends on $A$. These notations are only used in the introduction.}. Moreover, the coefficients of $\Hess_{g_{\e,n}}(f) - (\De_{g_{\e,n}} f)g_{\e,n}$ only depends on $g_{\e,n}$ and its first order derivatives and thus are bounded with respect to $\e$. Therefore one can roughly say that, as $\e\to 0$, the $\e^{-1}$ term in \eqref{intro calcul ricci} dominates and elements of $\ker\pth{ \L_{g_{\e,n}}^\star}$ must satisfy $f V =0$ and thus be trivial. We refer the reader to \zcref{section coercive estimate} for the rigorous and quantitative version of this argument, where it is shown that 
\begin{align}\label{coercivity}
    \l f \r_{H^2_\rho(B)} \lesssim \l \L_{g_{\e,n}}^\star(f) \r_{L^2_\rho(B)},
\end{align}
uniformly in $\e\to0$\footnote{See \zcref{section linear setting} for the definition of the weighted Sobolev spaces $H^2_\rho(B)$ and $L^2_\rho(B)$.}. The coercivity estimate \eqref{coercivity} can also be interpreted as a uniform lower bound on the spectrum of a weighted version of the fourth-order operator $\L_{g_{\e,n}} \L_{g_{\e,n}}^\star$. In conclusion, the large oscillations in the Ricci tensor of $g_{\e,n}$ kill the linear obstructions to the local deformation problem. To the best of our knowledge, this mechanism has never appeared in the literature, nor has the crucial use of the zeroth-order term in the adjoint of the linearized scalar curvature operator.

\saut
Even though the large oscillating coefficients of $\L_{g_{\e,n}}^\star$ are precisely the reasons why \eqref{coercivity} holds in weighted Sobolev spaces, they unfortunately give rise to a loss in $\e$ in the \textit{a priori} Schauder estimates in weighted Hölder spaces for (a weighted version of) the fourth-order operator $\L_{g_{\e,n}} \L_{g_{\e,n}}^\star$. Such estimates are crucial to obtain pointwise bounds, handle nonlinear terms and thus perform a fixed point. This loss in $\e$ explains why an approximate solution with arbitrary precision as presented in \zcref{section intro approximate}, i.e. producing an error of size $\e^{n+1}$ for any $n$ of our choice, is crucial to our proof since one can then choose $n$ large enough to compensate. Finally, note that most of the tools related to the deformation procedure are taken from \cite{CEM}.

\begin{remark}
    Note the obstruction-free gluing construction from \cite{czimek}, where oscillations are used to show flexibility of null transport equations near Minkowski spacetime arising from the characteristic formulation of general relativity.
\end{remark}

\subsection{Acknowledgements} The second author is supported by ERC-2023 AdG 101141855 BlaHSt.

\subsection{AI statement} 
No large language models or other generative AI tools were used to write or edit this manuscript, or verify any of the technical arguments and proofs. The use of such tools was limited to preliminary exploration, literature check and \texttt{tikz} drawing.

\section{An arbitrarily good approximate solution}\label{section approximate solution}

The first step in the proof of \zcref{thm:local} is the construction of an arbitrarily good approximate solution, i.e. a metric $g_{\e,n}$ satisfying the bound of \zcref{thm:local} with $g_{\e,n}-g_0$ localized but such that $\R(g_{\e,n}) - \wh{\ka}$ is of order $\e^{n+1}$, where $n\in\mathbb{N}$ is independent of $\e$ and will be chosen later.

\subsection{The high-frequency ansatz \texorpdfstring{$g_{\e,n}$}{}}

The metrics $g_{\e,n}$ will be defined by an oscillating ansatz based on several objects:
\begin{itemize}
    \item First, fix $u$ a smooth scalar function such that $\inf_B|\d u|>0$ where $|\d u|^2\vcentcolon= g_0^{-1}(\d u,\d u)$. The coordinate ball $B$ and the metric $g_0$ being fixed, such a function $u$ always exist. We define $N=\frac{\d u^\sharp}{|\d u|}$ where $\sharp$ is defined with respect to $g_0$, and define $N^\perp$ to be the set of vector fields orthogonal to $N$ for $g_0$.
    \item Let $\tg_0$ be the symmetric 2-tensor defined by 
    \begin{align*}
        \tg_0(N,X) & = 0, \hspace{1.7cm} \text{for all vector field $X$,}
        \\ \tg_0(X,Y) & = g_0(X,Y) , \quad \text{for all vector fields $X,Y\in N^\perp$.}
    \end{align*}
    It satisfies $\tr\tg_0 = d-1$, where the trace is defined with respect to $g_0$. Note that, in the vocabulary of \zcref{section intro approximate}, the tensor $\tg_0$ spans the orthogonal\footnote{For the scalar product induced by $g_0$.} of $\ker\pth{ \mathcal{P}_u }$ in the space of symmetric 2-tensors. 
    \item Consider $\tF$ a symmetric 2-tensor such that
    \begin{equation}\label{axiom F}
    \begin{aligned}
        \tF(N,X) & = 0, \quad \text{for all vector field $X$,}
        \\ \tr \tF & = 0,
        \\ |\tF| & = 1,
    \end{aligned}
    \end{equation}
    where $|\tF|\vcentcolon =\sqrt{ g_0^{ij}g_0^{k\ell}\tF_{ik}\tF_{j\ell} }$. Note that the existence of such $\tF$ requires $d\geq 3$. Moreover, such $\tF$ can easily be constructed in the following way: having fixed $(e_1,\dots,e_{d-1})$ an orthonormal frame of $N^\perp$ for $g_0$, the symmetric 2-tensor $ \sum_{i=1}^{d-1} a_i e_i^\flat \otimes e_i^\flat$ satisfies \eqref{axiom F} if and only if $\sum_{i=1}^{d-1}a_i = 0$ and $\sum_{i=1}^{d-1}a_i^2 =1$. Note also that, in the vocabulary of \zcref{section intro approximate}, $\tF$ is a generic non-zero element of $\ker\pth{ \mathcal{P}_u }$.
    \item Fix the leading oscillation profile to be a non-zero zero-mean trigonometric polynomial $\T$, i.e.
    \begin{align*}
        \T \in \enstq{\sum_{k=1}^m\pth{a_k\cos(k\cdot) + b_k\sin(k\cdot)}}{m\in\mathbb{N}^*, a_i,b_i\in\mathbb{R}}.
    \end{align*}
\end{itemize} 
In addition to the fixed objects $u$, $\tg_0$, $\tF$ and $\T$, the ansatz for $g_{\e,n}$ will involve unknown quantities:
\begin{itemize}
    \item some scalar functions $\pth{\ga^{(p)}}_{p\in\llbracket0,n\rrbracket}$,
    \item some oscillating scalar functions $\pth{\si^{(p)}}_{p\in\llbracket0,n\rrbracket}$, namely zero-mean trigonometric polynomials with coefficients in $C^\infty(M)$, i.e. functions of the form
    \begin{align*}
        (x,\th)\in M \times \mathbb{R} \longmapsto \sum_{k=1}^m\pth{a_k(x)\cos(k\th) + b_k(x)\sin(k\th)},
    \end{align*}
    for some $m\in\mathbb{N}^*$ and $a_i,b_i\in C^\infty(M)$.
\end{itemize}
We want to show the following proposition, where all the norms that appear are defined with $g_0$.

\begin{proposition}\label{prop R(gla)}
    Let $u$, $\tg_0$, $\tF$ and $\T$ be as above. For every $n\in\mathbb{N}$, there exists $C_n>0$, a choice of functions $\pth{\rho^{(p)}}_{p\in\llbracket0,n\rrbracket}$ and a choice of oscillating functions $\pth{\si^{(p)}}_{p\in\llbracket0,n\rrbracket}$ such that for $\e$ small enough the metric
    \begin{align}\label{main ansatz}
        g_{\e,n} & = g_0 + \sum_{p\in\llbracket0,n\rrbracket}\e^p\pth{ \e \T\pth{\frac{u}{\e}}  \ga^{(p)}  \tF + \e^2 \si^{(p)}\pth{\cdot,\frac{u}{\e}}\tg_0 } ,
    \end{align} 
    is smooth and satisfies for all $j\geq 0$
    \begin{align}\label{bound of the error}
        \l \R(g_{\e,n}) - \wh{\ka} \r_{C^j(B)} & \leq C_n \e^{n+1-j}. 
    \end{align}
    Moreover, the metric $g_{\e,n}$ satisfies the following properties:
    \begin{itemize}
        \item We have the support property
        \begin{align}\label{support property}
            \mathrm{supp}\pth{ g_{\e,n} - g_0 } \subset \mathrm{supp}(\chi),
        \end{align}
        and for all $j\geq 0$, we have the bound
        \begin{align}\label{bound of the derivative}
            \l g_{\e,n} - g_0 \r_{C^j(B)} \leq C_n \e^{1-j}.
        \end{align}
        \item The Ricci tensor of $g_{\e,n}$ satisfies 
        \begin{align}\label{bound of the ricci}
            \l \Ric(g_{\e,n}) +  \frac{1}{\e} \T''\pth{\frac{u}{\e}}  \chi\sqrt{\frac{\R(g_0) - \ka }{ \Pi \pth{ (\T')^2  }  }} |\d u|  \tF \r_{C^0(B)} \leq C_n . 
        \end{align}
    \end{itemize}
\end{proposition}

\subsection{Proof of \texorpdfstring{\zcref{prop R(gla)}}{}}

This section is devoted to the proof of \zcref{prop R(gla)}.

\subsubsection{Preliminaries and overview}\label{section preliminaries}

We first recall the expression in local coordinates of the scalar curvature operator, which is given by $\R(g)=\Q(g) + \S(g)$ where
\begin{equation}\label{Q(g) et S(g)}
\begin{aligned}
\Q(g) & = g^{ij} g^{k\ell} \pth{\dr_k \dr_i g_{j\ell}  -  \dr_k \dr_\ell g_{ij}} ,
\\ \S(g) & = g^{ij} g^{k\ell} g^{ab} \Big(  \dr_a g_{ij}  \dr_k g_{\ell b}   - \dr_i g_{ja}   \dr_k g_{\ell b}    - \half \dr_a g_{k i}    \dr_j g_{\ell b}   - \frac{1}{4} \dr_a g_{k\ell} \dr_b g_{ij}   +  \frac{3}{4} \dr_a g_{ik}     \dr_b g_{j\ell}  \Big).
\end{aligned}
\end{equation}
In the following, $\Q(g)$ and $\S(g)$ will respectively be called the quasilinear and semilinear parts of the scalar curvature.

\saut
Second, we introduce handy notations to manipulate oscillating quantities. Consider
\begin{align*}
    \tilde{F}:(x,\th)\in M \times \mathbb{R} \longmapsto a_0(x) + \sum_{k=1}^m\pth{a_k(x)\cos(k\th) + b_k(x)\sin(k\th)},
\end{align*}
a generic trigonometric polynomial with coefficients in $C^\infty(M)$ (not necessarily of zero mean, since here $a_0$ might be non-zero). Let $\ffi$ be a scalar function and define another scalar function by $F(x)=\tilde{F}(x,\ffi(x))$.
\begin{itemize}
    \item We say that $F$ is \textit{purely oscillating} when $a_0$ identically vanishes, and that it is \textit{resonant} when the $a_k$ and $b_k$ identically vanish if $k\geq 1$. We define the mean operator $\Pi$ by $\Pi (F)=a_0$. 
    \item Regarding derivatives, inspired by \cite{CB69}, we write
    \begin{align*}
        \dr_i \pth{ F(x,\ffi(x)) } = \dr_i \ffi \dr_\th \tilde{F}(x,\ffi(x)) + \tdr_i \tilde{F}(x,\ffi(x)),
    \end{align*}
    where $\dr_\th \tilde{F}$ and $\tdr_i \tilde{F}$ are the trigonometric polynomials with coefficients in $C^\infty(M)$ defined by
    \begin{align*}
        \dr_\th\tilde{F}(x,\th) & = \sum_{k=1}^m\pth{-ka_k(x)\sin(k\th) + kb_k(x)\cos(k\th)},
        \\ \tdr_i\tilde{F}(x,\th) & =  \dr_ia_0(x) + \sum_{k=1}^m\pth{\dr_ia_k(x)\cos(k\th) + \dr_ib_k(x)\sin(k\th)}.
    \end{align*}
\end{itemize}
As we will always compose trigonometric polynomial with coefficients in $C^\infty(M)$ with the phase $\ffi=\frac{u}{\e}$, we will never distinguish between $\tilde{F}$ and $F$.

\saut
The proof of \zcref{prop R(gla)} consists in expanding $\R(g_{\e,n})-\wh{\ka}$ by plugging the high-frequency ansatz \eqref{main ansatz} into the formulas \eqref{Q(g) et S(g)} (done in \zcref{section expansion inverse}, \zcref{section semilinear terms} and \zcref{section quasilinear terms}). This will result in an expansion of the form
\begin{align*}
    \R(g_{\e,n})-\wh{\ka} & = \sum_{p\in\llbracket0,n\rrbracket}\e^p \R^{(p)} + \GO{\e^{n+1}},
\end{align*}
with the $\R^{(p)}$'s depending on $\pth{\ga^{(p)},\si^{(p)}}_{p\in\llbracket0,n\rrbracket}$, see \zcref{section hierarchy}. In order to clarify and lighten the expressions of $\R^{(p)}$, and in particular their dependence on $\pth{\ga^{(p)},\si^{(p)}}_{p\in\llbracket0,n\rrbracket}$, we introduce the following notions: for $p\in\llbracket0,n\rrbracket$, a term is called 
\begin{itemize}
    \item \textit{$p$-forbidden} if it depends on $\pth{\ga^{(q)},\si^{(q)}}_{q\in\llbracket p+1,n\rrbracket}$,
    \item \textit{$p$-leading} if it depends on $\ga^{(p)}$ and is resonant, or if it depends on $\si^{(p)}$, 
    \item \textit{$p$-admissible} if it depends on $\ga^{(p)}$ and its first or second order derivatives and is purely oscillating, or if it depends on $\pth{\ga^{(q)},\si^{(q)}}_{q\in\llbracket 0,p-1\rrbracket}$ and their first or second order derivatives.
\end{itemize}
Note that if a term is $p$-admissible, then it is $p'$-admissible for all $p'\geq p$. This nomenclature will help exhibit a triangular structure in the quantities $\pth{\R^{(p)}}_{p\in\llbracket0,n\rrbracket}$.

\subsubsection{Expansion of the inverse metric}\label{section expansion inverse}
Before expanding the inverse metric, we introduce alternative notations regarding the metric $g_{\e,n}$, which we also write
as
\begin{align}\label{expansion g la}
    g_{\e,n} & =  \sum_{p\in\llbracket0,n+2\rrbracket}\e^p g^{(p)},
\end{align}
where, looking at \eqref{main ansatz}, we have 
\begin{align}\label{gp}
    g^{(p)} & = \mathbbm{1}_{p=0}g_0 + \T\pth{\frac{u}{\e}}  \ga^{(p-1)}  \tF   +  \si^{(p-2)}\pth{\cdot,\frac{u}{\e}}  \tg_0,
\end{align}
for all $p\in\llbracket0,n+2\rrbracket$, where by convention we have $\ga^{(q)}=\si^{(q)}=0$ if $q\notin\llbracket0,n\rrbracket$. We can now expand the inverse of the metric $g_{\e,n}$, which formally admits an expansion of the form
\begin{align}\label{expansion g-1}
    g_{\e,n}^{ij} & = \sum_{p\geq 0} \e^p \pth{g_{\e,n}^{ij}}^{(p)},
\end{align}
where we dropped the argument $\frac{u}{\e}$. Since the inverse metric is defined by the relation $\de^i_j=g_{\e,n}^{ik} (g_{\e,n})_{kj}$, the two expansions \eqref{expansion g la} and \eqref{expansion g-1} imply
\begin{align*}
    \de^i_j & = \sum_{p\geq 0}\e^p \sum_{\substack{r+s=p \\  0\leq r,s \leq p}}\pth{g_{\e,n}^{ik}}^{(r)} g_{kj}^{(s)}.
\end{align*}
Formally equating powers of $\e$ we see that 
\begin{align}
    \pth{g_{\e,n}^{ij}}^{(0)} & =g_0^{ij} , \label{g-1 0}
    \\ \pth{g_{\e,n}^{ij}}^{(p)}  & = - \sum_{\substack{r+s=p \\ 0\leq r \leq p-1 \\ 1\leq s \leq p}} g_0^{ik} \pth{g_{\e,n}^{j\ell}}^{(r)} g_{k\ell}^{(s)}  , \label{inverse induction}
\end{align}
for all $p\geq 1$. This formula allows us to define iteratively every coefficient in \eqref{expansion g-1}. More precisely, we can easily prove by induction on $p\geq 1$ that
\begin{align*}
    \pth{g_{\e,n}^{ij}}^{(p)} & = -  \T\pth{\frac{u}{\e}}  \ga^{(p-1)}  \tF^{ij}   -  \si^{(p-2)}\pth{\cdot,\frac{u}{\e}}  \tg_0^{ij}  + \widetilde{\pth{g_{\e,n}^{ij}}}^{(p)},
\end{align*}
where $\widetilde{\pth{g_{\e,n}^{ij}}}^{(p)}$ only depends on $\ga^{(q-1)}$ and $\si^{(q-2)}$ for $q\leq p-1$, and where in $\tF^{ij} $ and $\tg_0^{ij}$ the indices are raised with $g_0$. In particular, this implies that
\begin{align}\label{g-1 main}
    \pth{g_{\e,n}^{ij}}^{(p)} & = -  \T\pth{\frac{u}{\e}}  \ga^{(p-1)}  \tF^{ij}  + \text{$(p-1)$-admissible},
\end{align}
for all $p\geq 1$.

\subsubsection{Expansion of the semilinear terms}\label{section semilinear terms}

In order to expand the semilinear terms $\S(g_{\e,n})$, we first expand the first order derivatives of $g_{\e,n}$. From \eqref{main ansatz} we find 
\begin{align}\label{expansion dg}
    \dr_i (g_{\e,n})_{k\ell} & = \sum_{p\in\llbracket0,n\rrbracket}\e^p \pth{ \dr_i (g_{\e,n})_{k\ell} }^{(p)} + \GO{\e^{n+1}},
\end{align}
where
\begin{equation*}
\begin{aligned}
    \pth{ \dr_i (g_{\e,n})_{k\ell} }^{(p)}  & = \mathbbm{1}_{p=0} \dr_i (g_0)_{k\ell} + \T'\pth{\frac{u}{\e}} |\d u| \ga^{(p)} N_i \tF_{k\ell} 
    \\&\quad + \T\pth{\frac{u}{\e}} \dr_i\pth{ \ga^{(p-1)}  \tF_{k\ell}}  + |\d u|  \dr_\th\si^{(p-1)}\pth{\cdot,\frac{u}{\e}} N_i (\tg_0)_{k\ell} 
     + \tdr_i\pth{\si^{(p-2)}(\tg_0)_{k\ell}}\pth{\cdot,\frac{u}{\e}}.
\end{aligned}
\end{equation*}
This rewrites
\begin{equation}\label{dg p}
    \begin{aligned}
        \pth{ \dr_i (g_{\e,n})_{k\ell} }^{(p)}  & = \mathbbm{1}_{p=0} \dr_i (g_0)_{k\ell} + \T'\pth{\frac{u}{\e}} |\d u| \ga^{(p)} N_i \tF_{k\ell}  + \text{$p$-admissible}.
    \end{aligned}
\end{equation}
We thus obtain the expansion
\begin{align*}
    \S(g_{\e,n}) & = \sum_{p\in\llbracket0,n\rrbracket} \e^p\S^{(p)} + \GO{\e^{n+1}},
\end{align*}
where the $\S^{(p)}$'s are schematically of the form
\begin{align*}
    \S^{(p)} & = \sum_{\substack{ r+s+t+p'+p''=p \\ 0\leq r,s,t,p',p''\leq p }} (g_{\e,n}^{-1})^{(r)}(g_{\e,n}^{-1})^{(s)}(g_{\e,n}^{-1})^{(t)} (\dr g_{\e,n})^{(p')} (\dr g_{\e,n})^{(p'')}.
\end{align*}
According to \eqref{g-1 main} and since $r,s,t\leq p$, the three terms $(g_{\e,n}^{-1})^{(r)}$, $(g_{\e,n}^{-1})^{(s)}$ and $(g_{\e,n}^{-1})^{(t)}$ are all $p$-admissible. Moreover, according to \eqref{dg p} and since $p',p''\leq p$, the two terms $(\dr g_{\e,n})^{(p')}$ and $(\dr g_{\e,n})^{(p'')}$ won't give $p$-forbidden terms, and will only give $p$-leading terms if $p'=p$ and/or $p''=p$ (which in particular forces $r=s=t=0$). For simplicity, we distinguish between $p=0$ and $p\geq 1$. If $p=0$, \eqref{dg p} with $p=0$ implies
\begin{align*}
    \S^{(0)} & =   g_0^{ij} g_0^{k\ell} g_0^{ab} \bigg(  \pth{\dr_a (g_{\e,n})_{ij}}^{(0)}  \pth{\dr_k (g_{\e,n})_{\ell b}}^{(0)}  - \pth{\dr_i (g_{\e,n})_{ja}}^{(0)}   \pth{\dr_k (g_{\e,n})_{\ell b}}^{(0)} 
    \\&\hspace{2cm} - \half \pth{\dr_a (g_{\e,n})_{k i}}^{(0)}   \pth{ \dr_j (g_{\e,n})_{\ell b}}^{(0)}  - \frac{1}{4} \pth{\dr_a (g_{\e,n})_{k\ell}}^{(0)} \pth{\dr_b (g_{\e,n})_{ij}}^{(0)} 
    \\&\hspace{7cm} +  \frac{3}{4} \pth{\dr_a (g_{\e,n})_{ik}}^{(0)}     \pth{\dr_b (g_{\e,n})_{j\ell}}^{(0)}   \bigg)
    \\ & = \S(g_0)  + (\T')^2\pth{\frac{u}{\e}} |\d u|^2 (\ga^{(0)})^2 \bigg(  \tr\tF \tF_{NN}   -  \frac{3}{2} \tF_{N}^b \tF_{N b}   - \frac{1}{4}  (\tr\tF)^2  +  \frac{3}{4} |\tF|^2 \bigg)
    +  \text{$0$-admissible}
    \\& = \S(g_0)  +  \frac{3}{4} \Pi\pth{(\T')^2} |\d u|^2 (\ga^{(0)})^2     +  \text{$0$-admissible},
\end{align*}
where we used \eqref{axiom F}, and also we noted that the crossed terms are $0$-admissible because, even though they depend on $\ga^{(0)}$, they are purely oscillating. Now, if $p\geq 1$, we have
\begin{align*}
    \S^{(p)} & =  g_0^{ij} g_0^{k\ell} g_0^{ab} \bigg(  \pth{\dr_a (g_{\e,n})_{ij}}^{(0)}  \pth{\dr_k (g_{\e,n})_{\ell b}}^{(p)}  + \pth{\dr_a (g_{\e,n})_{ij}}^{(p)}  \pth{\dr_k (g_{\e,n})_{\ell b}}^{(0)}  
    \\&\hspace{2cm} - \pth{\dr_i (g_{\e,n})_{ja}}^{(0)}   \pth{\dr_k (g_{\e,n})_{\ell b}}^{(p)} - \pth{\dr_i (g_{\e,n})_{ja}}^{(p)}   \pth{\dr_k (g_{\e,n})_{\ell b}}^{(0)}  
    \\&\hspace{2cm} - \half \pth{\dr_a (g_{\e,n})_{k i}}^{(0)}   \pth{ \dr_j (g_{\e,n})_{\ell b}}^{(p)} - \half \pth{\dr_a (g_{\e,n})_{k i}}^{(p)}   \pth{ \dr_j (g_{\e,n})_{\ell b}}^{(0)}    
    \\&\hspace{2cm} - \frac{1}{4} \pth{\dr_a (g_{\e,n})_{k\ell}}^{(0)} \pth{\dr_b (g_{\e,n})_{ij}}^{(p)} - \frac{1}{4} \pth{\dr_a (g_{\e,n})_{k\ell}}^{(p)} \pth{\dr_b (g_{\e,n})_{ij}}^{(0)}
    \\&\hspace{2cm} +  \frac{3}{4} \pth{\dr_a (g_{\e,n})_{ik}}^{(0)}     \pth{\dr_b (g_{\e,n})_{j\ell}}^{(p)}  +  \frac{3}{4} \pth{\dr_a (g_{\e,n})_{ik}}^{(p)}     \pth{\dr_b (g_{\e,n})_{j\ell}}^{(0)}  \bigg)
     + \text{$p$-admissible}.
\end{align*}
Since $p\geq 1$, \eqref{dg p} implies that the terms $ \pth{\dr g_{\e,n}}^{(0)}$ are all $p$-admissible. Moreover, from the two bits of $ \pth{\dr g_{\e,n}}^{(0)}$, only the oscillating one will give some $p$-leading terms when multiplied to $\T'\pth{\frac{u}{\e}} |\d u| \ga^{(p)} N \tF$ since $\dr g_0 \T'\pth{\frac{u}{\e}} |\d u| \ga^{(p)} N \tF$, even though it depends on $\ga^{(p)}$, is purely oscillating. Therefore, we have
\begin{align*}
    \S^{(p)} & = 2(\T')^2\pth{\frac{u}{\e}} |\d u|^2 \ga^{(0)} \ga^{(p)}  \bigg(   \tr\tF \tF_{N N}   - \frac{3}{2}  \tF_{N}^b  \tF_{N b}    - \frac{1}{4}  (\tr\tF)^2 +  \frac{3}{4}  |\tF|^2 \bigg)
    + \text{$p$-admissible}
    \\& =   \frac{3}{2} \Pi\pth{(\T')^2} |\d u|^2 \ga^{(0)} \ga^{(p)}    + \text{$p$-admissible},
\end{align*}
where we again used \eqref{axiom F}.

\subsubsection{Expansion of the quasilinear terms}\label{section quasilinear terms}

In order to expand the quasilinear terms $\Q(g_{\e,n})$, we first expand the second order derivatives of $g_{\e,n}$. From \eqref{main ansatz} we find
\begin{align}\label{expansion d2g}
    \dr_j\dr_i (g_{\e,n})_{k\ell} & = \sum_{p\in\llbracket-1,n\rrbracket} \e^p\pth{\dr_j\dr_i (g_{\e,n})_{k\ell} }^{(p)} + \GO{\e^{n+1}},
\end{align}
where
\begin{align*}
    &\pth{\dr_j\dr_i (g_{\e,n})_{k\ell} }^{(p)} 
    \\& = \mathbbm{1}_{p=0} \dr_j\dr_i (g_{0})_{k\ell} + \T''\pth{\frac{u}{\e}} |\d u|^2 \ga^{(p+1)} N_i N_j \tF_{k\ell} 
    \\&\quad + \dr^2_\th \si^{(p)}\pth{\cdot,\frac{u}{\e}}|\d u|^2 N_j N_i (\tg_0)_{k\ell}  
    + \T'\pth{\frac{u}{\e}}\pth{ \dr_j \pth{ |\d u| \ga^{(p)} N_i  \tF_{k\ell}  }  +  |\d u| N_j \dr_i\pth{\ga^{(p)}  \tF_{k\ell} }  } 
    \\&\quad  + \pth{  \tdr_j \pth{  \dr_\th \si^{(p-1)}|\d u| N_i (\tg_0)_{k\ell}  } + |\d u| N_j  \tdr_i\pth{\dr_\th\si^{(p-1)}(\tg_0)_{k\ell}} }\pth{\cdot,\frac{u}{\e}} 
    \\&\quad +    \T\pth{\frac{u}{\e}} \dr_j\dr_i\pth{\ga^{(p-1)}  \tF_{k\ell} } + \tdr_j   \tdr_i\pth{\si^{(p-2)}(\tg_0)_{k\ell}}\pth{\cdot,\frac{u}{\e}}. 
\end{align*}
This rewrites
\begin{equation}\label{d2g p}
    \begin{aligned}
        \pth{\dr_j\dr_i (g_{\e,n})_{k\ell} }^{(p)} & = \mathbbm{1}_{p=0} \dr_j\dr_i (g_{0})_{k\ell} + \T''\pth{\frac{u}{\e}} |\d u|^2 \ga^{(p+1)} N_i N_j \tF_{k\ell} 
        \\&\quad + \dr^2_\th \si^{(p)}\pth{\cdot,\frac{u}{\e}}|\d u|^2 N_j N_i (\tg_0)_{k\ell} 
         + \text{$p$-admissible}.
    \end{aligned}
\end{equation}
We thus obtain the expansion
\begin{align*}
    \Q(g_{\e,n}) = \sum_{p\in\llbracket-1,n\rrbracket}\e^p\Q^{(p)} + \GO{\e^{n+1}},
\end{align*}
where the $\Q^{(p)}$'s are schematically of the form
\begin{align*}
    \Q^{(p)} & = \sum_{\substack{ r+s+p'=p\\0\leq r,s \leq p+1 \\ -1 \leq p'\leq p }} (g_{\e,n}^{-1})^{(r)}(g_{\e,n}^{-1})^{(s)} (\dr^2 g_{\e,n})^{(p')}.
\end{align*}
As opposed to the semilinear terms, the quasilinear terms can bring $p$-forbidden terms if $p'=p$ through $(\dr^2 g_{\e,n})^{(p')}$, and the two inverse metric coefficients can bring $p$-leading terms when $p'=-1$ and $r,s=p+1$. Therefore, we distinguish between $p=-1$, $p=0$ and $p\geq 1$. If $p=-1$, then \eqref{d2g p} with $p=-1$ gives
\begin{equation}\label{Q-1}
\begin{aligned}
    \Q^{(-1)} & =   g_0^{ij} g_0^{k\ell} \pth{ \pth{\dr_k \dr_i (g_{\e,n})_{j\ell}}^{(-1)}  -  \pth{\dr_k \dr_\ell (g_{\e,n})_{ij}}^{(-1)} } 
    \\& =   \T''\pth{\frac{u}{\e}} |\d u|^2 \ga^{(0)}  \pth{  \tF_{NN}  - \tr\tF }
    \\& = 0,
\end{aligned}
\end{equation}
where we used \eqref{axiom F}. If $p=0$, then 
\begin{align*}
    \Q^{(0)} & = \pth{ g_0^{ij} \pth{g_{\e,n}^{k\ell}}^{(1)} + \pth{g_{\e,n}^{ij}}^{(1)} g_0^{k\ell} } \pth{ \pth{\dr_k \dr_i (g_{\e,n})_{j\ell}}^{(-1)}  -  \pth{\dr_k \dr_\ell (g_{\e,n})_{ij}}^{(-1)} }
    \\&\quad +  g_0^{ij}g_0^{k\ell} \pth{ \pth{\dr_k \dr_i (g_{\e,n})_{j\ell}}^{(0)}  -  \pth{\dr_k \dr_\ell (g_{\e,n})_{ij}}^{(0)} }.
\end{align*}
Now, according to \eqref{d2g p}, the second term $g_0^{-1}g_0^{-1}(\dr^2g_{\e,n})^{(0)}$ contains, because of $\ga^{(1)}$, a $0$-forbidden term but its tensorial structure will cancel it as in \eqref{Q-1}. For the first term, we use in addition \eqref{g-1 main}. Therefore,
\begin{align*}
    \Q^{(0)} & = \Q(g_0) -  (\T\T'')\pth{\frac{u}{\e}} |\d u|^2 (\ga^{(0)})^2 \pth{ g_0^{ij} \tF^{k\ell} + \tF^{ij} g_0^{k\ell} } \pth{ N_k N_i \tF_{j\ell}  -  N_k N_\ell \tF_{ij} }
    \\&\quad +  \dr^2_\th \si^{(0)}\pth{\cdot,\frac{u}{\e}}|\d u|^2 g_0^{ij}g_0^{k\ell} \pth{  N_k N_i (\tg_0)_{j\ell}  -  N_k N_\ell (\tg_0)_{ij} }
     + \text{$0$-admissible}
    \\& = \Q(g_0)+ \Pi(\T\T'') |\d u|^2 (\ga^{(0)})^2  - (d-1) \dr^2_\th \si^{(0)}\pth{\cdot,\frac{u}{\e}}|\d u|^2 + \text{$0$-admissible},
\end{align*}
where we also used $\tg_0(N,\cdot)=0$ and $\tr\tg_0=d-1$. Finally, if $p\geq 1$, then cases where $0\leq p'\leq p-2$ (thus forcing $r,s\leq p$) only produce $p$-admissible terms, so that
\begin{align*}
    \Q^{(p)} & = \pth{ g_0^{ij} \pth{g_{\e,n}^{k\ell}}^{(p+1)}  + \pth{g_{\e,n}^{ij}}^{(p+1)} g_0^{k\ell} } \pth{ \pth{\dr_k \dr_i (g_{\e,n})_{j\ell}}^{(-1)}  -  \pth{\dr_k \dr_\ell (g_{\e,n})_{ij}}^{(-1)} } 
    \\&\quad +  g_0^{ij} g_0^{k\ell} \pth{ \pth{\dr_k \dr_i (g_{\e,n})_{j\ell}}^{(p)}  -  \pth{\dr_k \dr_\ell (g_{\e,n})_{ij}}^{(p)} } 
    \\&\quad + \pth{ g_0^{ij} \pth{g_{\e,n}^{k\ell}}^{(1)} + \pth{g_{\e,n}^{ij}}^{(1)} g_0^{k\ell} } \pth{ \pth{\dr_k \dr_i (g_{\e,n})_{j\ell}}^{(p-1)}  -  \pth{\dr_k \dr_\ell (g_{\e,n})_{ij}}^{(p-1)} } 
     + \text{$p$-admissible}.
\end{align*}
For the first line in the above expression of $\Q^{(p)}$, we use \eqref{g-1 main}. For the second line, we look at \eqref{d2g p}: the $p$-forbidden $\ga^{(p+1)}$ terms will vanish as in \eqref{Q-1} and the only $p$-leading term comes from $\dr^2\si^{(p)}$. For the third line, we see from \eqref{d2g p} that the $\ga^{(p)}$ terms are the only $p$-leading ones. Therefore, using also the properties of $\tF$ and $\tg_0$ we find
\begin{align*}
    \Q^{(p)} & = 2 \Pi (\T\T'') |\d u|^2 \ga^{(0)} \ga^{(p)} - (d-1) \dr^2_\th \si^{(p)}\pth{\cdot,\frac{u}{\e}}|\d u|^2  + \text{$p$-admissible}.
\end{align*}

\subsubsection{The hierarchy}\label{section hierarchy}

By combining the various expansions of \zcref{section semilinear terms} and \zcref{section quasilinear terms} we find
\begin{align*}
    \R(g_{\e,n})-\wh{\ka} & = \sum_{p\in\llbracket0,n\rrbracket} \e^p\R^{(p)} + \GO{\e^{n+1}},
\end{align*}
where, if $p=0$ then
\begin{align*}
    \R^{(0)} & =  \R(g_0) - \wh{\ka} + \Pi\pth{\T\T'' + \frac{3}{4}(\T')^2 } |\d u|^2 (\ga^{(0)})^2 
     - (d-1) \dr^2_\th \si^{(0)}\pth{\cdot,\frac{u}{\e}}|\d u|^2   + \widetilde{\R}^{(0)},
\end{align*}
and if $p\in\llbracket1,n\rrbracket$ then
\begin{align*}
    \R^{(p)} & =   2\Pi\pth{\T\T'' + \frac{3}{4}(\T')^2 } |\d u|^2 \ga^{(0)} \ga^{(p)}  - (d-1) \dr^2_\th \si^{(p)}\pth{\cdot,\frac{u}{\e}}|\d u|^2   + \widetilde{\R}^{(p)},
\end{align*}
where 
\begin{align*}
    \widetilde{\R}^{(p)} = \text{$p$-admissible},
\end{align*}
for every $p\in\llbracket0,n\rrbracket$. Note that for every (zero-mean or not) trigonometric polynomial $\T$ we have 
\begin{align*}
    \Pi \pth{\T \T''  +  \frac{3}{4}(\T')^2 }= -\frac{1}{4}\Pi \pth{ (\T')^2  }.
\end{align*}
Note also that \eqref{definition of kappa hat} implies
\begin{align*}
    \R(g_0) - \wh{\ka} & =  \chi^2(\R(g_0) - \ka). 
\end{align*}
Therefore, in order to prove \zcref{prop R(gla)}, we choose the functions $\ga^{(p)}$ and the oscillating functions $\si^{(p)}$ to be such that $\R^{(p)}=0$ for all $p\in\llbracket0,n\rrbracket$, which translates as the following hierarchy of equations 
\begin{align}
     \ga^{(0)} & = 2 \chi\sqrt{\frac{\R(g_0) - \ka }{ \Pi \pth{ (\T')^2  } |\d u|^2 }} , \label{eq rho 0}
     \\  \dr^2_\th \si^{(0)}   & = \frac{1}{(d-1)|\d u|^2} (\mathrm{Id}-\Pi)\pth{\widetilde{\R}^{(0)}} , \label{eq si 0}
\end{align}
and
\begin{align}
      \ga^{(p)} & =  \frac{ \chi^{-1}\Pi \pth{\widetilde{\R}^{(p)}} }{\sqrt{\Pi \pth{ (\T')^2} |\d u|^2 \pth{\R(g_0) - \ka } }   }, \label{eq rho p}
      \\ \dr^2_\th \si^{(p)}   & = \frac{1}{(d-1)|\d u|^2} (\mathrm{Id}-\Pi)\pth{\widetilde{\R}^{(p)}}, \label{eq si p}
\end{align}
for $p\in\llbracket1,n\rrbracket$\footnote{Note that the equation we get for $\ga^{(p)}$ is $\ga^{(p)}  = \frac{2\Pi\pth{ \widetilde{\R}^{(p)} }}{\Pi \pth{ (\T')^2  }|\d u|^2\ga^{(0)}}$ which becomes \eqref{eq rho p} after replacing $\ga^{(0)}$ according to \eqref{eq rho 0}.}. Now, thanks to the $\widetilde{\R}^{(p)}$ being $p$-admissible, this hierarchy of definitions admits a strict triangular structure in the sense that 
\begin{itemize}
    \item the right-hand side of \eqref{eq rho 0} only depends on background quantities, and the right-hand side of \eqref{eq rho p} only depends on $\left\{ \ga^{(0)},\si^{(0)},\dots,\ga^{(p-1)},\si^{(p-1)}\right\}$,
    \item the right-hand side of \eqref{eq si 0} only depends on $\ga^{(0)}$, and the right-hand side of \eqref{eq si p} only depends on $\left\{ \ga^{(0)},\si^{(0)},\dots,\ga^{(p-1)},\si^{(p-1)},\ga^{(p)}\right\}$.
\end{itemize}
Moreover, \eqref{eq rho 0} and \eqref{eq rho p} completely define $\ga^{(0)}$ and $\ga^{(p)}$, and the equations \eqref{eq si 0} and \eqref{eq si p} are easily solved by hand as follows: if 
\begin{align*}
    \mathcal{T}(x,\th) = \sum_{k=1}^n\pth{a_k(x)\cos(k\th) + b_k(x)\sin(k\th)},
\end{align*}
is a zero-mean trigonometric polynomial with coefficients in $C^\infty(M)$ then
\begin{align*}
    \si = \sum_{k=1}^n\pth{-\frac{1}{k^2}a_k(x)\cos(k\th) - \frac{1}{k^2} b_k(x)\sin(k\th)}
\end{align*}
is a zero-mean trigonometric polynomial with coefficients in $C^\infty(M)$ solving $\dr_\th^2\si=\mathcal{T}$. Therefore, we can choose iteratively $\ga^{(0)}$, $\si^{(0)}$, $\ga^{(1)}$, $\si^{(1)}$ etc. according to \eqref{eq rho 0}-\eqref{eq si p}.

\subsubsection{Properties of $g_{\e,n}$}\label{section properties}

To conclude the proof of~\zcref{prop R(gla)}, we prove that $g_{\e,n}$ is smooth and satisfies~\eqref{support property}, then compute the Ricci term in~\eqref{bound of the ricci}. 

\saut
Note already the above hierarchy of definitions \eqref{eq rho 0}-\eqref{eq si 0}-\eqref{eq rho p}-\eqref{eq si p} define a smooth $g_{\e,n}$ on $\{\chi>0\}$. The smoothness of $g_{\e,n}$ on $B$ follows from \eqref{claim} below: indeed, \eqref{claim} together with the fact that $\chi\de^{-M}\longrightarrow 0$ for all $M\in\mathbb{N}$ when $\de\to 0$, shows that all $\ga^{(p)}$'s and $\si^{(p)}$'s can be smoothly extended by zero outside of $\mathrm{supp}(\de)$\footnote{To be precise, what \eqref{claim} is showing for the $\si^{(p)}\pth{\cdot,\frac{u}{\e}}$'s appearing in $g_{\e,n}$ is that they are trigonometric polynomials with coefficients that can be smoothly extended by zero outside of $\mathrm{supp}(\de)$.}, thus producing a smooth $g_{\e,n}$ on $B$ satisfying \eqref{support property}.

\begin{lemma}
    For every multi-index $\b$ and every $0\leq p \leq n$, there exists $C>0$ and $M\in\mathbb{N}$ such that
    \begin{align}\label{claim}
        \abs{\dr^\b\ga^{(p)}}+\abs{\tdr^\b \si^{(p)}}
        &\leq C\chi\de^{-M},
    \end{align}
    on $\{\de>0\}$.
\end{lemma}

\begin{proof}
We start by noting that $\dr_i\chi^{\pm1}=\pm\chi^{\pm1}\de^{-2}\dr_i\de$ so that 
\begin{align}\label{cutoff estimates}
    \abs{\dr^\b\chi^{\pm1}}&\leq C_\b\chi^{\pm1}\de^{-2|\b|}.
\end{align}
Our goal is to prove \eqref{claim} by induction on $p$, starting with $p=0$: 
\begin{itemize}
    \item For $\ga^{(0)}$, we look at \eqref{eq rho 0}. Since by assumption $\R(g_0)-\ka>0$ on $B$ and since $u$ and $\T$ are chosen so that $|\d u|>0$ and $\Pi\pth{(\T')^2}>0$, the function $\sqrt{\frac{\R(g_0) - \ka }{ \Pi \pth{ (\T')^2  } |\d u|^2 }}$ is smooth and positive on $\overline{B}$. Therefore, according to \eqref{cutoff estimates}, $\ga^{(0)}$ defined by \eqref{eq rho 0} indeed satisfies \eqref{claim}. 
    \item For $\si^{(0)}$, we note that in view of the algebraic structure of the scalar curvature and in view of the definition of $p$-admissible terms (see \zcref{section preliminaries}), the right-hand side of \eqref{eq si 0} is a trigonometric polynomials with coefficients being products of derivatives of $\ga^{(0)}$. Since $\chi\leq 1$, estimates like \eqref{claim} are stable by product, so that if $\ga^{(0)}$ satisfies \eqref{claim}, then so does $\si^{(0)}$.
\end{itemize}
We now assume that $\ga^{(p')}$ and $\si^{(p')}$ satisfy \eqref{claim} for all $0\leq p'\leq p$ for some $p\leq n-1$, and prove \eqref{claim} for $p+1$:
\begin{itemize}
    \item For $\ga^{(p+1)}$, we look at \eqref{eq rho p}. It shows that, in order to obtain \eqref{claim} for $\ga^{(p+1)}$, we need to show that $\Pi \pth{\widetilde{\R}^{(p+1)}}$ can be estimated with at least $\chi^2$ instead of simply $\chi$. In view of the algebraic structure of the scalar curvature, $\widetilde{\R}^{(p+1)}$ is a polynomial in derivatives of $g_0$ and of $g^{(q)}$ (defined in \eqref{expansion g la} and \eqref{gp}) for $1\leq q \leq n$ (with the constraint that $\widetilde{\R}^{(p+1)}$ is $p$-admissible), i.e. a linear combination of terms of the form
    \begin{align*}
        \prod_{i\in I_1} \dr^{\b_i}g_0 \times \prod_{i\in I_2} \dr^{\mu_i}g^{(q_i)}.
    \end{align*}
    Now, if $\#I_2\leq 1$, we have 
    \begin{align*}
        \Pi \pth{ \prod_{i\in I_1} \dr^{\b_i}g_0 \times \prod_{i\in I_2} \dr^{\mu_i}g^{(q_i)} } = 0,
    \end{align*}
    so that the only terms contributing to $\Pi \pth{\widetilde{\R}^{(p+1)}}$ are such that $\#I_2\geq 2$. In particular, each term in $\Pi \pth{\widetilde{\R}^{(p+1)}}$ contains factors of the form $\ga^{(q_1)}\ga^{(q_2)}$, $\ga^{(q_1)}\si^{(q_2)}$ or $\si^{(q_1)}\si^{(q_2)}$ with $q_1,q_2\leq p$. In particular, by induction we can apply \eqref{claim} to these factors and get 
    \begin{align*}
        \abs{\dr^\beta \Pi \pth{\widetilde{\R}^{(p+1)}} } \lesssim \chi^2 \de^{-M},
    \end{align*}
    for every $\beta$ and some $M\in\mathbb{N}$, which together with \eqref{eq rho p} and \eqref{cutoff estimates} proves that $\ga^{(p+1)}$ satisfy \eqref{claim}.
    \item For $\si^{(p+1)}$, the argument is identical to the one given above for $\si^{(0)}$: in view of the definition of $p$-admissible terms, the right-hand side of \eqref{eq si p} is a trigonometric polynomials with coefficients being products of derivatives of $\ga^{(p')}$ for $p'\leq p+1$ and of $\si^{(p'')}$ for $p''\leq p$. Since by induction \eqref{claim} holds for these quantities and since \eqref{claim} is stable by product, $\si^{(p+1)}$ satisfies \eqref{claim}.
\end{itemize}
This concludes the induction, and thus the proof of the lemma.
\end{proof}

We conclude the proof of~\zcref{prop R(gla)} by computing $\Ric(g_{\e,n})$. In coordinates,
\begin{align*}
    \Ric(g)_{ij}
    &=\dr_k\Ga(g)^k_{ij}-\dr_i\Ga(g)^k_{jk}
      +\Ga(g)^k_{ka}\Ga(g)^a_{ij}-\Ga(g)^k_{ia}\Ga(g)^a_{jk}.
\end{align*}
By~\eqref{main ansatz}, one derivative of $\e\T\pth{\frac{u}{\e}}\ga^{(0)}\tF$ gives the order-zero oscillating term in the Christoffel symbols,
\begin{align}\label{christoffel}
    \Ga(g_{\e,n})^k_{ij}
    &=\Ga(g_0)^k_{ij}
      +\half\T'\pth{\frac{u}{\e}}\ga^{(0)}|\d u|
       \pth{N_i\tF_j^k+N_j\tF_i^k-N^k\tF_{ij}}+\GO{\e},
\end{align}
where the remainder is $\GO{\e}$ in $C^0(B)$ and $\GO{1}$ in $C^1(B)$. This shows that the quadratic terms in $\Ga(g_{\e,n})$ in the Ricci tensor are bounded, and that the $\e^{-1}$ term comes from differentiating $\T'\pth{\frac{u}{\e}}$ in~\eqref{christoffel}. We thus get
\begin{align*}
    \Ric(g_{\e,n})_{ij}
    &=\frac{1}{2\e}\T''\pth{\frac{u}{\e}}\ga^{(0)}|\d u|^2
      \Big(N_i\tF_{jN}+N_j\tF_{iN}-\tF_{ij}
     -N_i\pth{\tF_{jN}+N_j\tr\tF-\tF_{Nj}}\Big)+\GO{1}.
\end{align*}
By~\eqref{axiom F}, the bracket reduces to $-\tF_{ij}$. Substituting~\eqref{eq rho 0} gives
\begin{align*}
    \Ric(g_{\e,n})
    &=-\frac{1}{2\e}\T''\pth{\frac{u}{\e}}\ga^{(0)}|\d u|^2\tF+\GO{1}\\
    &=-\frac{1}{\e}\T''\pth{\frac{u}{\e}}\chi
       \sqrt{\frac{\R(g_0)-\ka}{\Pi((\T')^2)|\d u|^2}}|\d u|^2\tF+\GO{1}.
\end{align*}
This proves~\eqref{bound of the ricci} and completes the proof of~\zcref{prop R(gla)}.

\section{Solving the linear deformation problem}\label{section local deformation}

\zcref{prop R(gla)} provides approximate solutions to the problem set by \zcref{thm:local}. We need to promote these approximate solutions to exact solutions, which will be done by solving the following local deformation problem: for each $n\in\mathbb{N}$ and each $\e$ small enough, find a symmetric 2-tensor $h_{\e,n}$ smooth, supported in $\overline{B}$, of size $\e$ and such that $\R( g_{\e,n} + h_{\e,n}) = \wh{\ka}$. Expanding the scalar curvature operator, this is equivalent to
\begin{align}\label{equation for remainder}
     \L_{g_{\e,n}}(h_{\e,n})   = -\pth{ \R(g_{\e,n}) - \wh{\ka} } - \NL_{g_{\e,n}}(h_{\e,n}),
\end{align}
where $\L_{g_{\e,n}}$ is the linearized scalar curvature operator at $g_{\e,n}$ and $\NL_{g_{\e,n}}$ contains the nonlinear terms. Solving \eqref{equation for remainder} will be done iteratively, based on a procedure to solve the linear deformation problem
\begin{align}\label{Lg(h)=S}
    \L_{g_{\e,n}}(h) & = S, 
\end{align}
with the source $S$ and the solution $h$ belonging to weighted Sobolev spaces defined in the next section, the exact statement being postponed to \zcref{proposition:variational-solution} below. 

\subsection{Functional setting for the linear analysis}\label{section linear setting}

We define weighted Sobolev spaces for functions defined on $B$ adapted to our local deformation problem. 

\saut
If $\rho$ is a positive function on $B$, we denote by $L^2_\rho(B)$ the set of functions (or tensor fields) $f$ such that $f\rho^\half\in L^2(B)$, where $L^2(B)$ is the $L^2$ space defined with the metric $g_0$. We denote $\l f \r_{L^2_\rho(B)}=\l f \rho^\half \r_{L^2(B)}$ and the pairing $\ps{f_1,f_2}_{L^2_\rho(B)} = \ps{f_1\rho^\half,f_2\rho^\half}_{L^2(B)}$ makes $L^2_\rho(B)$ a Hilbert space. If $k\in\mathbb{N}$, $H^k_\rho(B)$ denotes the set of functions (or tensor fields) whose covariant derivatives (with respect to $g_0$) up to and including order $k$ are in $L^2_\rho(B)$. It is a Hilbert space with norm
\begin{align*}
    \l f \r_{H^k_\rho(B)}^2 & = \sum_{j=0}^k \l \nab_{g_0}^j f \r_{L^2_\rho(B)}^2.
\end{align*}
Recall from \cite{foote} that the distance function to $\dr B$ for the metric $g_0$, denoted $\operatorname{dist}_{g_0}(\cdot,\dr B)$ is a smooth function near $\dr B$. We define the following open subsets of $B$ for $t>0$
\begin{align*}
    B_t \vcentcolon = \enstq{x\in B}{ \operatorname{dist}_{g_0}(x,\dr B)>t}.
\end{align*}
As in \cite{corvino,CEM}, the weight $\rho$ considered in this article is any smooth function satisfying $0< \rho \leq 1$, being equal to $e^{-\frac{1}{\operatorname{dist}_{g_0}(\cdot,\dr B)}}$ in $B\setminus B_{t_1}$ and equal to $1$ in $B_{t_2}$, for some $0<t_1<t_2$ small enough so that $B_{t_2}$ is not empty.

\subsection{Weighted coercive estimate for \texorpdfstring{$\L^\star_{g_{\e,n}}$}{}}\label{section coercive estimate}

The key to the linear deformation problem is the following weighted coercive estimate for  $\L^\star_{g_{\e,n}}$, namely the formal $L^2$ adjoint of $\L_{g_{\e,n}}$.

\begin{proposition}\label{proposition:coercive estimate}
    For every $n\in\mathbb{N}$, there exist $C_n>0$ and $\e_n>0$ such that for every $0<\e<\e_n$ we have
    \begin{align}\label{coercive estimate}
        \l f \r_{H^2_\rho(B)} \leq C_n \l \L^\star_{g_{\e,n}}(f) \r_{L^2_\rho(B)},
    \end{align}
    for every $f\in H^2_\rho(B)$.
\end{proposition}

As it is standard in the gluing literature, the weighted estimate \eqref{coercive estimate} can be obtained by integrating the following $t$-uniform estimate: for every $n\in\mathbb{N}$, there exist $C_n>0$ and $\e_n>0$ such that for every $0<\e<\e_n$ and every $t>0$ small enough we have
\begin{align}\label{coercive estimate 2}
    \l f \r_{H^2(B_t)} \leq C_n \l \L^\star_{g_{\e,n}}(f) \r_{L^2(B_t)},
\end{align}
for every $f\in H^2(B_t)$. We don't repeat here the argument to promote \eqref{coercive estimate 2} to \eqref{coercive estimate} (see \cite[Proposition 3.1]{CEM} for instance), and prove \eqref{coercive estimate 2} in \zcref{section elliptic estimate} and \zcref{section removing L2 term} below.

\subsubsection{Uniform elliptic estimate}\label{section elliptic estimate}

We start by proving a $\e$-uniform elliptic estimate.

\begin{lemma}\label{lemma: elliptic estimate}
    For every $n\in\mathbb{N}$, there exist $C_n>0$ and $\e_n>0$ such that for every $0<\e<\e_n$ and every $t>0$ small enough we have
    \begin{align}\label{uniform elliptic estimate}
        \l f \r_{H^2(B_t)} \leq C_n \pth{ \l \L^\star_{g_{\e,n}}(f) \r_{L^2(B_t)} + \l f \r_{L^2(B_t)} },
    \end{align}
    for every $f\in H^2(B_t)$.
\end{lemma}

\begin{proof}
    We denote by $L^2(B_t,g_{\e,n})$ the $L^2$ space defined with $g_{\e,n}$ instead of $g_0$. From the expression
    \begin{align}\label{expression de l'ajoint}
        \L_{g_{\e,n}}^\star(f) & = \Hess_{g_{\e,n}}(f) - (\De_{g_{\e,n}} f)g_{\e,n} - f \Ric(g_{\e,n}),
    \end{align}
    we deduce
    \begin{align*}
        \l \L_{g_{\e,n}}^\star(f) \r_{L^2(B_t,g_{\e,n})}^2 
        & = \l \Hess_{g_{\e,n}}(f) \r_{L^2(B_t,g_{\e,n})}^2  + (d-2)\l \De_{g_{\e,n}} f \r_{L^2(B_t,g_{\e,n})}^2  + \l f \Ric(g_{\e,n}) \r_{L^2(B_t,g_{\e,n})}^2  
        \\&\quad + 2 \ps{  f \R(g_{\e,n}) , \De_{g_{\e,n}} f}_{L^2(B_t,g_{\e,n})} - 2 \ps{ \Hess_{g_{\e,n}}(f) ,  f \Ric(g_{\e,n}) }_{L^2(B_t,g_{\e,n})},
    \end{align*}
    which shows (since $d\geq 3$) that
    \begin{align*}
        \l \Hess_{g_{\e,n}}(f) \r_{L^2(B_t,g_{\e,n})}^2   & \leq  \l \L_{g_{\e,n}}^\star(f) \r_{L^2(B_t,g_{\e,n})}^2   - 2 \ps{  f \R(g_{\e,n}) , \De_{g_{\e,n}} f}_{L^2(B_t,g_{\e,n})} 
        \\&\quad + 2 \ps{ \Hess_{g_{\e,n}}(f) ,  f \Ric(g_{\e,n}) }_{L^2(B_t,g_{\e,n})}.
    \end{align*}
    Because of the bound \eqref{bound of the derivative}, if $\e$ is small enough we have
    \begin{align}\label{comparison of L2 norms}
       \abs{\ps{h_1,h_2}_{L^2(B_t,g_{\e,n})}-\ps{h_1,h_2}_{L^2(B_t)}}\leq C\e\l h_1\r_{L^2(B_t)}\l h_2\r_{L^2(B_t)},
    \end{align}
    for some $C$ depending only on $n$ and for every tensors $h_1$ and $h_2$, and where we recall that $L^2(B_t)$ is the $L^2$ space defined with $g_0$. From this we deduce
    \begin{equation}\label{inter A}
    \begin{aligned}
        \l \Hess_{g_{\e,n}}(f) \r_{L^2(B_t)}^2   & \lesssim  \l \L_{g_{\e,n}}^\star(f) \r_{L^2(B_t)}^2   +  \abs{\ps{  f \R(g_{\e,n}) , \De_{g_{\e,n}} f}_{L^2(B_t)}} 
        \\&\quad +  \abs{\ps{ \Hess_{g_{\e,n}}(f) ,  f \Ric(g_{\e,n}) }_{L^2(B_t)}},
    \end{aligned}
    \end{equation}
    Using the expression of the Hessian in coordinates
    \begin{align*}
        \Hess_{g_{\e,n}}(f)_{ij} - \Hess_{g_{0}}(f)_{ij} = \pth{ \Ga(g_0)^k_{ij} - \Ga(g_{\e,n})^k_{ij} } \dr_k f,
    \end{align*}
    and using also \eqref{bound of the derivative} and a $t$-uniform interpolation inequality, we have
    \begin{equation}\label{inter B}
    \begin{aligned}
        \l \Hess_{g_{\e,n}}(f) - \Hess_{g_{0}}(f)\r_{L^2(B_t)}^2 & \lesssim \l f \r_{H^1(B_t)}^2
        \\& \lesssim \frac{1}{C} \l f \r_{H^2(B_t)}^2 + C \l f \r_{L^2(B_t)}^2.
    \end{aligned}
    \end{equation}
    Moreover, we also have the $t$-uniform estimate for the background metric $g_0$
    \begin{align*}
        \l f \r_{H^2(B_t)}^2\lesssim \l \Hess_{g_0}(f) \r_{L^2(B_t)}^2 + \l f \r_{L^2(B_t)}^2.
    \end{align*}
    Choosing $C$ large enough in \eqref{inter B} to absorb the $H^2$ term, we obtain
    \begin{align*}
        \l f \r_{H^2(B_t)}^2 & \lesssim \l \Hess_{g_{\e,n}}(f) \r_{L^2(B_t)}^2 + \l f \r_{L^2(B_t)}^2,
    \end{align*}
    uniformly in $t$ and $\e$. The estimate \eqref{inter A} then implies
    \begin{equation}\label{inter C}
    \begin{aligned}
        \l f \r_{H^2(B_t)}^2 & \lesssim \l \L_{g_{\e,n}}^\star(f) \r_{L^2(B_t)}^2 + \l f \r_{L^2(B_t)}^2
        \\&\quad + \abs{ \ps{  f \R(g_{\e,n}) , \De_{g_{\e,n}} f}_{L^2(B_t)}  }
         + \abs{ \ps{ \Hess_{g_{\e,n}}(f) ,  f \Ric(g_{\e,n}) }_{L^2(B_t)} } .
    \end{aligned}
    \end{equation}

    \saut
    We now bound the two $L^2$-scalar products in \eqref{inter C}, starting with the easiest, namely the one involving the scalar curvature of $g_{\e,n}$. First, \eqref{bound of the error} shows that $\R(g_{\e,n})$ is uniformly bounded with respect to $\e$ so that
    \begin{align*}
        \abs{ \ps{  f \R(g_{\e,n}) , \De_{g_{\e,n}} f}_{L^2(B_t)} } & \lesssim \abs{ \int_{B_t} f \De_{g_{\e,n}} f \dVol_{g_0} }
        \\& \lesssim \abs{ \int_{B_t} f \De_{g_{0}} f \dVol_{g_0} } + \abs{ \int_{B_t} f \pth{\De_{g_{\e,n}} - \De_{g_0}} f \dVol_{g_0} }
        \\& \lesssim \abs{ \int_{B_t} f \De_{g_{0}} f \dVol_{g_0} }  + \abs{ \int_{B_t} \pth{ g_{\e,n}^{ij} - g_0^{ij} } f \dr_i\dr_j f \dVol_{g_0} } 
        \\&\quad + \abs{ \int_{B_t} \pth{ g_{\e,n}^{ij}\Ga(g_{\e,n})^k_{ij} - g_0^{ij}\Ga(g_{0})^k_{ij} } f \dr_k f \dVol_{g_0} },
    \end{align*}
    where we also used the expression of the Laplace-Beltrami operator in coordinates. Using now \eqref{bound of the derivative} and the $t$-uniform interpolation inequality, we obtain
    \begin{align}\label{inter E}
        \abs{ \ps{  f \R(g_{\e,n}) , \De_{g_{\e,n}} f}_{L^2(B_t)} } & \lesssim \frac{1}{C} \l f \r_{H^2(B_t)}^2 + C \l f \r_{L^2(B_t)}^2.
    \end{align}
    We now turn to the second $L^2$-scalar product in \eqref{inter C}. From \eqref{bound of the ricci}, we already see that
    \begin{equation}\label{inter D}
    \begin{aligned}
        &\abs{ \ps{ \Hess_{g_{\e,n}}(f) ,  f \Ric(g_{\e,n}) }_{L^2(B_t)} }
        \\&\lesssim  \abs{\ps{ \Hess_{g_{\e,n}}(f) ,  f U_{\e,n} }_{L^2(B_t)} } + \abs{\ps{ \Hess_{g_{\e,n}}(f) ,  f  \frac{1}{\e} \T''\pth{\frac{u}{\e}} V  }_{L^2(B_t)} } ,
    \end{aligned}
    \end{equation}
    where $U_{\e,n}$ is a symmetric 2-tensor which is uniformly bounded with respect to $\e$ and where
    \begin{align}\label{definition of V}
        V \vcentcolon = \chi\sqrt{\frac{\R(g_0) - \ka }{ \Pi \pth{ (\T')^2  }  }} |\d u|  \tF.
    \end{align}
    From the uniform bound on $U_{\e,n}$ and \eqref{inter B} we already see that
    \begin{align*}
        \abs{\ps{ \Hess_{g_{\e,n}}(f) ,  f U_{\e,n} }_{L^2(B_t)} } \lesssim \frac{1}{C} \l f \r_{H^2(B_t)}^2 + C \l f \r_{L^2(B_t)}^2.
    \end{align*}
    For the second scalar product in \eqref{inter D} we need a more precise expansion of the Hessian compared to \eqref{inter B}. From \eqref{christoffel}, we see that
    \begin{align*}
        \Hess_{g_{\e,n}}(f)_{ij}  & = \Hess_{g_{0}}(f)_{ij} -   \T'\pth{\frac{u}{\e}} |\d u|^{-1}  \pth{ N_i V_{j}^k + N_j V_{i}^k - N^k V_{ij} } \dr_k f 
         + \wt{\Ga(g_{\e,n})}^k_{ij} \dr_k f,
    \end{align*}
    for some $\wt{\Ga(g_{\e,n})}^k_{ij}$ satisfying the bound
    \begin{align}\label{bound christoffel tilde}
        \l \wt{\Ga(g_{\e,n})}^k_{ij} \r_{C^0(B)} \lesssim \e.
    \end{align}
    Using $V(N,\cdot)=0$ (follows from \eqref{definition of V} and \eqref{axiom F}) and $\T'\T''=\half((\T')^2)'$, we thus obtain
    \begin{align*}
        &\abs{\ps{ \Hess_{g_{\e,n}}(f) ,  f  \frac{1}{\e} \T''\pth{\frac{u}{\e}} V  }_{L^2(B_t)} } 
        \\& \lesssim \underbrace{\abs{\ps{ \Hess_{g_{0}}(f) ,  f  \frac{1}{\e} \T''\pth{\frac{u}{\e}} V  }_{L^2(B_t)} }}_{=\vcentcolon I}  
         + \underbrace{\abs{  \int_{B_t}    \frac{1}{\e|\d u|} ((\T')^2)'\pth{\frac{u}{\e}} |V|^2  f N( f )  \dVol_{g_0} }}_{=\vcentcolon II}
        \\&\quad + \underbrace{\abs{  \int_{B_t}  \frac{1}{\e} \wt{\Ga(g_{\e,n})}^k_{ij} \T''\pth{\frac{u}{\e}} V^{ij} f \dr_k f    \dVol_{g_0} }}_{=\vcentcolon III}.
    \end{align*}
    For $III$, we simply use \eqref{bound christoffel tilde} to get
    \begin{align*}
        III \lesssim \frac{1}{C} \l f \r_{H^2(B_t)}^2 + C \l f \r_{L^2(B_t)}^2.
    \end{align*}
    For $II$, we write
    \begin{align*}
        \frac{1}{\e|\d u|}  ((\T')^2)'\pth{\frac{u}{\e}} & = \frac{1}{|\d u|^2} N\pth{ (\T')^2\pth{\frac{u}{\e}} },
    \end{align*}
    to get
    \begin{align*}
        II & = \abs{  \int_{B_t}   \frac{1}{|\d u|^2} N\pth{ (\T')^2\pth{\frac{u}{\e}} } |V|^2  f N( f )  \dVol_{g_0} }.
    \end{align*}
    Now, if $t$ is small enough, we can ensure that $\mathrm{supp}(\chi)\subset B_t$, so that $V$ is smooth and compactly supported in $B_t$ (recall \eqref{definition of V}), and there will be no boundary terms in the integration by parts performed to estimate $II$ or $I$ below. Knowing this, we integrate by parts in the expression of $II$ above to get
    \begin{align*}
        II & = \abs{ \int_{B_t} (\T')^2\pth{\frac{u}{\e}} \div_{g_0}\pth{ \frac{1}{|\d u|^2} |V|^2  f N( f ) N }\dVol_{g_0} }
        \\& \lesssim \frac{1}{C} \l f \r_{H^2(B_t)}^2 + C \l f \r_{L^2(B_t)}^2.
    \end{align*}
    For $I$, we first integrate by parts out the Hessian (still with no boundary terms) and then expand the divergence:
    \begin{align*}
        I & = \abs{\ps{ \d f ,  \div_{g_0}\pth{ f  \frac{1}{\e} \T''\pth{\frac{u}{\e}} V }  }_{L^2(B_t)} }
        \\& \lesssim \abs{\ps{ \d f ,  \frac{1}{\e} \T''\pth{\frac{u}{\e}} \div_{g_0}\pth{ f   V }  }_{L^2(B_t)} } + \abs{\ps{ \d f , f \frac{|\d u|}{\e^2} \T'''\pth{\frac{u}{\e}} \iota_NV   }_{L^2(B_t)} },
    \end{align*}
    where $\iota_NV$ is the 1-form defined by $\iota_NV(X)=V(N,X)$. In view of \eqref{definition of V} and \eqref{axiom F}, we have $\iota_NV=0$ so that the second term in this inequality vanishes. For the first one, we write
    \begin{align*}
        \frac{1}{\e}  \T''\pth{\frac{u}{\e}} & = \frac{1}{|\d u|} N \pth{  \T'\pth{\frac{u}{\e}} },
    \end{align*}
    and integrate by parts to get
    \begin{align*}
        I & \lesssim \abs{  \int_{B_t}    \T'\pth{\frac{u}{\e}}  \div_{g_0}\pth{\frac{1}{|\d u|} \ps{\d f , \div_{g_0}\pth{ f   V }}_{g_0} N } \dVol_{g_0} }
        \\& \lesssim \frac{1}{C} \l f \r_{H^2(B_t)}^2 + C \l f \r_{L^2(B_t)}^2.
    \end{align*}
    Collecting all the estimates above, we have shown that the right-hand side of \eqref{inter D} can be bounded by $\frac{1}{C} \l f \r_{H^2(B_t)}^2 + C \l f \r_{L^2(B_t)}^2$ uniformly with respect to $\e$ and with $C$ yet to be determined. Together with \eqref{inter E} and \eqref{inter C}, this finally shows that
    \begin{align*}
        \l f \r_{H^2(B_t)}^2 & \lesssim \l \L_{g_{\e,n}}^\star(f) \r_{L^2(B_t)}^2 + \l f \r_{L^2(B_t)}^2 + \frac{1}{C} \l f \r_{H^2(B_t)}^2 + C \l f \r_{L^2(B_t)}^2.
    \end{align*}
    We can then choose $C$ large enough to absorb the $H^2$ term in the left-hand side and thus conclude the proof of the lemma.
\end{proof}

\subsubsection{Removing the $L^2$ term}\label{section removing L2 term}

We now prove the coercive estimate \eqref{coercive estimate 2}, restated in the following lemma.

\begin{lemma}
    For every $n\in\mathbb{N}$, there exist $C_n>0$ and $\e_n>0$ such that for every $0<\e<\e_n$ and every $t>0$ small enough we have
    \begin{align*}
        \l f \r_{H^2(B_t)} \leq C_n \l \L^\star_{g_{\e,n}}(f) \r_{L^2(B_t)},
    \end{align*}
    for every $f\in H^2(B_t)$.
\end{lemma}

\begin{proof}
    We argue by contradiction. If the lemma fails, then there exists two sequences of positive numbers $(\e_j)_{j\geq0}$ and $(t_j)_{j\geq 0}$ both converging towards 0, and functions $f_j\in H^2(B_{t_j})$ such that
    \begin{align}\label{contradiction}
        \l f_j \r_{H^2(B_{t_j})} \geq  j \l \L^\star_{g_{\e_j,n}}(f_j) \r_{L^2(B_{t_j})}.
    \end{align}
    Let $\tilde{f}_j$ be the extension of $f_j$ from $B_{t_j}$ to $B$. Since $t_j\to 0$, we have a $j$-uniform estimate of the form
    \begin{align}\label{extension}
        \l f_j \r_{H^2(B_{t_j})} \leq \l \tilde{f}_j \r_{H^2(B)} \lesssim \l f_j \r_{H^2(B_{t_j})}.
    \end{align}
    We normalize the sequence so that $\l \tilde{f}_j \r_{L^2(B)}=1$. Applying \eqref{uniform elliptic estimate} and using \eqref{contradiction} we get
    \begin{align*}
        \l f_j \r_{H^2(B_{t_j})} & \lesssim \l \L^\star_{g_{\e_j,n}}(f_j) \r_{L^2(B_{t_j})} + \l f_j \r_{L^2(B_{t_j})} 
        \\& \lesssim j^{-1} \l f_j \r_{H^2(B_{t_j})} + 1,
    \end{align*}
    so that for $j$ large enough we get a uniform bound $\l f_j \r_{H^2(B_{t_j})}\lesssim 1$. With \eqref{extension} this gives the uniform bound $\l \tilde{f}_j \r_{H^2(B)}\lesssim 1$. By the Rellich theorem and up to extraction we get the existence of $f_\infty\in H^2(B)$ such that
    \begin{align}
        \tilde{f}_j \underset{j\to +\infty}{\rightharpoonup} f_\infty & \quad\text{in $H^2(B)$,}\label{weak conv}
        \\ \tilde{f}_j \underset{j\to +\infty}{\longrightarrow} f_\infty & \quad\text{in $H^1(B)$.}\label{strong conv}
    \end{align}
    Together with the normalization $\l \tilde{f}_j \r_{L^2(B)}=1$, \eqref{strong conv} implies 
    \begin{align}\label{normalization}
        \l f_\infty \r_{L^2(B)}=1.
    \end{align}

    \saut
    We start by showing that $\chi f_\infty=0$. Using \eqref{bound of the derivative} and \eqref{bound of the ricci} and the expansions in coordinates that can be found in the proof of \zcref{lemma: elliptic estimate}, we rewrite the operator $\L^\star_{g_{\e_j,n}}$ as 
    \begin{align*}
        \L^\star_{g_{\e_j,n}}(f) & =  \frac{1}{\e_j} \T''\pth{\frac{u}{\e_j}} f V + P_j(f),
    \end{align*}
    where $V$ has been defined in \eqref{definition of V} and where $P_j$ is a second order differential operator with coefficients bounded with respect to $j$, which implies in particular that $(P_j(f_j))_{j\geq 0}$ is bounded in $L^2(B')$ for every $B'\Subset B$. Since $t_j\to 0$, we have $\mathrm{supp}(\chi)\subset B_{t_j}$ for $j$ large enough, so that we can write
    \begin{align*}
        \l \T''\pth{\frac{u}{\e_j}} f_\infty V \r_{L^2(\mathrm{supp}(\chi))} 
        & \lesssim  \l  f_j - f_\infty \r_{L^2(\mathrm{supp}(\chi))} +  \l \T''\pth{\frac{u}{\e_j}} f_j V \r_{L^2(\mathrm{supp}(\chi))}
        \\& \lesssim  \l  f_j - f_\infty \r_{L^2(\mathrm{supp}(\chi))} +  \e_j \pth{ \l  \L^\star_{g_{\e_j,n}}(f_j)  \r_{L^2(\mathrm{supp}(\chi))} + \l  P_j(f_j)  \r_{L^2(\mathrm{supp}(\chi))} }.
    \end{align*}
    Using \eqref{weak conv}, \eqref{strong conv} and \eqref{contradiction}, this implies
    \begin{align*}
        \l \T''\pth{\frac{u}{\e_j}} f_\infty V \r_{L^2(\mathrm{supp}(\chi))}  \underset{j\to +\infty}{\longrightarrow} 0.
    \end{align*}
    However we have
    \begin{align*}
        \l \T''\pth{\frac{u}{\e_j}} f_\infty V \r_{L^2(\mathrm{supp}(\chi))}^2 & = \Pi \pth{ (\T'')^2 } \int_{\mathrm{supp}(\chi)} f_\infty^2 |V|^2_{g_0}\dVol_{g_0} 
        \\&\quad + \int_{\mathrm{supp}(\chi)} (\mathrm{Id}-\Pi)\pth{ (\T'')^2 }\pth{\frac{u}{\e_j}} f_\infty^2 |V|^2_{g_0}\dVol_{g_0} .
    \end{align*}
    By the Riemann-Lebesgue lemma, the second integral converges to 0 when $j\to +\infty$ so that we end up with $f_\infty V =0$, which implies 
    \begin{align}\label{zero set}
        f_\infty = 0 \quad \text{almost everywhere on $\{\chi>0\}$,}
    \end{align}
    in view of the definition of $V$ in \eqref{definition of V}.

    \saut
    We now obtain some regularity for $f_\infty$, by considering the trace of \eqref{expression de l'ajoint} which reads
    \begin{align*}
        \tr_{g_{\e_j,n}} \L_{g_{\e_j,n}}^\star\pth{f} & =   - (d-1) \De_{g_{\e_j,n}} f - f \R(g_{\e_j,n}).
    \end{align*}
    Therefore, if $\zeta\in C^\infty_c(B)$ and if $j$ is large enough so that $\mathrm{supp}(\zeta)\subset B_{t_j}$ we can compute
    \begin{equation}\label{trace equation}
    \begin{aligned}
        \int_B \zeta \tr_{g_{\e_j,n}} \L_{g_{\e_j,n}}^\star\pth{\tilde{f}_j} \dVol_{g_{\e_j,n}} & = (d-1) \int_B \ps{\d\zeta,\d \tilde{f}_j}_{g_{\e_j,n}}  \dVol_{g_{\e_j,n}} 
         - \int_B \zeta \tilde{f}_j \R(g_{\e_j,n})  \dVol_{g_{\e_j,n}}.
    \end{aligned}
    \end{equation}
    From \eqref{bound of the derivative}, \eqref{contradiction} and \eqref{strong conv} we get the limits
    \begin{align*}
        \int_B \zeta \tr_{g_{\e_j,n}} \L_{g_{\e_j,n}}^\star\pth{\tilde{f}_j} \dVol_{g_{\e_j,n}} & \underset{j\to +\infty}{\longrightarrow} 0,
        \\ \int_B \ps{\d\zeta,\d \tilde{f}_j}_{g_{\e_j,n}}  \dVol_{g_{\e_j,n}} & \underset{j\to +\infty}{\longrightarrow} \int_B \ps{\d\zeta,\d f_\infty}_{g_{0}}  \dVol_{g_{0}}.
    \end{align*}
    Moreover, recalling \eqref{definition of kappa hat} we have
    \begin{align*}
       \tilde{f}_j \R(g_{\e_j,n}) - f_\infty \R(g_{0}) & = \pth{\tilde{f}_j - f_\infty} \R(g_{\e_j,n}) + f_\infty \pth{ \R(g_{\e_j,n}) - \wh{\ka} } 
         - f_\infty  \chi^2(\R(g_0) - \ka) .
    \end{align*}
    Thanks to \eqref{zero set}, the third term vanishes and using \eqref{bound of the error} and \eqref{strong conv} we get
    \begin{align*}
        \int_B \zeta \tilde{f}_j \R(g_{\e_j,n})  \dVol_{g_{\e_j,n}} & \underset{j\to +\infty}{\longrightarrow} \int_B \zeta  f_\infty \R(g_{0})  \dVol_{g_{0}}.
    \end{align*}
    Therefore we can pass to the limit in \eqref{trace equation} and get
    \begin{align*}
       \int_B \pth{ (d-1)  \ps{\d\zeta,\d f_\infty}_{g_{0}}    -  \zeta  f_\infty \R(g_{0}) } \dVol_{g_{0}}  = 0,
    \end{align*}
    which shows that $f_\infty$ satisfies $-(d-1)\De_{g_0}f_\infty - f_\infty \R(g_0)=0$ on $B$ in the sense of distribution. By elliptic regularity, $f_\infty$ is smooth on $B$. In particular, we can upgrade \eqref{zero set} to
    \begin{align}\label{zero set 2}
        f_{\infty | \mathrm{supp}(\chi)} = 0.
    \end{align}
     
    \saut
    Now, let $B'\Subset B\setminus \mathrm{supp}(\chi)$. Since $B'\subset B_{t_j}$ for $j$ large enough, \eqref{contradiction} together with the fact that $g_{\e,n}=g_0$ outside of $\mathrm{supp}(\chi)$ implies 
    \begin{align*}
        \l \L^\star_{g_{0}}\pth{\tilde{f}_j} \r_{L^2(B')} \underset{j\to +\infty}{\longrightarrow} 0.
    \end{align*}
    However, \eqref{weak conv} implies that $\L^\star_{g_{0}}\pth{\tilde{f}_j}$ converges weakly to $\L^\star_{g_{0}}(f_\infty)$ in $L^2(B')$, so that $\L^\star_{g_{0}}(f_\infty)=0$ on $B'$. Since this holds for every $B'\Subset B\setminus \mathrm{supp}(\chi)$ we have $\L^\star_{g_{0}}(f_\infty)=0$ on $B\setminus \mathrm{supp}(\chi)$. In view of the smoothness of $f_\infty$ and \eqref{zero set 2}, we conclude that $\L^\star_{g_{0}}(f_\infty)=0$ on the whole of $B$. Since $\mathrm{supp}(\chi)$ cannot be an embedded hypersurface of $B$, \eqref{zero set 2} and \cite[Proposition 2.6]{corvino} imply that we must have $f_\infty\equiv 0$ on $B$, which contradicts \eqref{normalization}. This concludes the proof.
\end{proof}

As explained after its statement, this concludes the proof of \zcref{proposition:coercive estimate}.

\subsection{Variational method}

Now that the coercive estimate from \zcref{proposition:coercive estimate} is proved, weak solutions to \eqref{Lg(h)=S} in appropriate weighted Sobolev spaces can be obtained from a standard variational argument. 

\begin{proposition}\label{proposition:variational-solution}
    Let $n\in\mathbb N$ be fixed and $\e>0$ be small enough. There exists a linear map $\Psi_{\e,n}:L^2_{\rho^{-1}}(B)\longrightarrow H^2_\rho(B)$ with the following properties:
    \begin{itemize}
        \item For every $S\in L^2_{\rho^{-1}}(B)$, $\Psi_{\e,n}(S)\in H^2_\rho(B)$ is a weak solution of 
        \begin{align*}
        \L_{g_{\e,n}} \pth{ \rho \L_{g_{\e,n}}^\star\pth{ \Psi_{\e,n}(S) }}=S.
        \end{align*}
        \item We have the bound
        \begin{align}\label{H2 bound for psi}
            \l \Psi_{\e,n}(S) \r_{H^2_\rho(B)} \leq C_n \l S \r_{L^2_{\rho^{-1}}(B)},
        \end{align}
        for every $S\in L^2_{\rho^{-1}}(B)$ and for some $C_n>0$ independent of $\e$.
    \end{itemize}
\end{proposition}

\begin{proof}
    For $n\in\mathbb{N}$, $\e>0$ and $S\in L^2_{\rho^{-1}}(B)$, define the functional $\F_{\e,n,S}:H^2_\rho(B)\longrightarrow \mathbb{R}$ by
    \begin{align*}
        \F_{\e,n,S}(f) \vcentcolon = \int_B \pth{ \half \abs{\L_{g_{\e,n}}^\star(f)}^2_{g_{\e,n}}\rho - S f } \dVol_{g_{\e,n}}.
    \end{align*}
    If we denote by $\mu$ the infimum $\F_{\e,n,S}$ over $H^2_\rho(B)$, then $\F_{\e,n,S}(0)=0$ already gives $\mu\leq 0$. Now, using first \eqref{comparison of L2 norms} to go from $L^2$ norms defined with $g_{\e,n}$ to $L^2$ norms defined with $g_0$, then Cauchy-Schwartz and then \eqref{coercive estimate}, we obtain
    \begin{equation}\label{lower bound functional}
    \begin{aligned}
         \F_{\e,n,S}(f) & \gtrsim \half \l \L_{g_{\e,n}}^\star(f) \r_{L^2_\rho(B)}^2 - \l S f  \r_{L^1(B)}
         \\& \gtrsim \half \l \L_{g_{\e,n}}^\star(f) \r_{L^2_\rho(B)}^2 - \l S \r_{L^2_{\rho^{-1}}(B)} \l f \r_{L^2_\rho(B)}
         \\& \gtrsim \half \l \L_{g_{\e,n}}^\star(f) \r_{L^2_\rho(B)}^2 - \l S \r_{L^2_{\rho^{-1}}(B)} \l f \r_{H^2_\rho(B)}
         \\& \gtrsim \l f \r_{H^2_\rho(B)}^2 - \l S \r_{L^2_{\rho^{-1}}(B)} \l f \r_{H^2_\rho(B)},
    \end{aligned}
    \end{equation}
    which shows that $\mu$ is finite. Abstract Hilbert space arguments, see \cite[Proposition 3.2]{CEM}, then show the existence of a unique minimizer $f\in H^2_\rho(B)$ of $\F_{\e,n,S}$ being a weak solution of $\L_{g_{\e,n}}\pth{ \rho \L_{g_{\e,n}}^\star(f)} = S$. From the last inequality in \eqref{lower bound functional} and $\F_{\e,n,S}(f)=\mu\leq 0$ we find $\l f \r_{H^2_\rho(B)} \lesssim \l S \r_{L^2_{\rho^{-1}}(B)}$. The linearity of $\Psi_{\e,n}$ follows from the uniqueness of the minimizer and the linearity of the Euler-Lagrange equation associated to our family of functionals. This concludes the proof of the proposition.
\end{proof}

\section{Solving the nonlinear deformation problem}\label{section nonlinear deformation}

\zcref{proposition:variational-solution} produces weak solutions of equations of the form \eqref{Lg(h)=S}. To control the nonlinear term in \eqref{equation for remainder}, we need a weighted H\"older estimate. We prove that estimate in \zcref{section schauder} and use it for the fixed point in \zcref{section nonlinear iteration}.

\subsection{Functional setting for the nonlinear analysis}\label{section nonlinear setting}

Following \cite{CEM}, we introduce weighted Hölder spaces to perform the nonlinear analysis, where all derivatives and balls are defined with respect to $g_0$. Fix some $\a\in(0,1)$ and choose the weight $\rho$ of \zcref{section linear setting} to be positive on $B$. Take $\phi>0$ smooth on $B$ with $\phi \leq\frac14\operatorname{dist}_{g_0}(\cdot,\dr B)$ and $\phi=\operatorname{dist}_{g_0}(\cdot,\dr B)^2$ near $\dr B$. For $\ffi=\phi^r\rho^s$, $r,s\in\mathbb R$, and $f\in C^{k,\a}_{\mathrm{loc}}(B)$, set
\begin{align*}
    \l f\r_{C^{k,\a}_{\phi,\ffi}(B)}
    &\vcentcolon=\sup_{x\in B}\ffi(x)\left(
    \sum_{j=0}^k\phi(x)^j\l\nab^j f\r_{C^0\pth{B\pth{x,\frac{\phi(x)}{2}}}}
        +\phi(x)^{k+\a}\bra{\nab^k f}_{\a,B\pth{x,\frac{\phi(x)}{2}}}
    \right).
\end{align*}
Here $\bra{f}_{\a,\Om}$ is the H\"older seminorm
\begin{equation*}
    \bra{f}_{\a,\Om}=\sup_{\substack{x,y\in\Om\\x\neq y}}\frac{|f(x)-f(y)|}{\operatorname{dist}_{g_0}(x,y)^\a}.
\end{equation*}
For tensor fields we take this seminorm componentwise in a fixed finite atlas. We now define two spaces for functions
\begin{align*}
    \B_0 &\vcentcolon= C^{0,\a}_{\phi,\phi^{4+\frac{d}{2}}\rho^{-\half}}(B)\cap L^2_{\rho^{-1}}(B),\\
    \B_4 &\vcentcolon= C^{4,\a}_{\phi,\phi^{ \frac{d}{2} }\rho^\half}(B)\cap H^2_\rho(B),
\end{align*}
and one space for symmetric 2-tensors
\begin{align*}
    \B_2 &\vcentcolon= C^{2,\a}_{\phi,\phi^{2 + \frac{d}{2}}\rho^{-\half}}(B)\cap L^2_{\rho^{-1}}(B).
\end{align*}

\subsection{Weighted Schauder estimate for \texorpdfstring{$\rho^{-1} \L_{g_{\e,n}} \rho \L_{g_{\e,n}}^\star$}{}}\label{section schauder}

In this section, we prove an \textit{a priori} Schauder estimate for the weighted elliptic fourth-order operator $\rho^{-1} \L_{g_{\e,n}} \rho \L_{g_{\e,n}}^\star$. It is based on a scaling argument similar to the one found in \cite[Appendix A]{CEM} but taking into account the dependence on $\e$. For the rest of the article, set $\ffi\vcentcolon=\phi^{\frac{d}{2}}\rho^\half$.

\begin{lemma}\label{lemma:schauder}
For each $n\in\mathbb N$, there is $\e_n>0$ such that for every $0<\e<\e_n$ and every integer $k\geq0$ we have 
\begin{equation}\label{schauder estimate}
    \l f\r_{C^{k+4,\a}_{\phi,\ffi}(B)}
    \leq C_{n,k}\e^{-\b_k}\pth{\l\rho^{-1}\L_{g_{\e,n}}\pth{\rho\L_{g_{\e,n}}^\star(f)}\r_{C^{k,\a}_{\phi,\phi^4\ffi}(B)}+\l f\r_{L^2_\rho(B)}},
\end{equation}
for every $f\in C^{k+4,\a}_{\phi,\ffi}(B)\cap L^2_\rho(B)$, where $\b_k\vcentcolon = k+4+\a+\frac{d}{2}$ and $C_{n,k}>0$ is independent of $\e$.
\end{lemma}

\begin{proof}
Adapting the strategy of \cite[Appendix A]{CEM} to our $\e$-dependent setting, we rescale by $r=\e\phi$ to obtain uniform bounds on the derivatives of the rescaled metric. We cover $\overline B$ by finitely many relatively compact subcharts and in each chart we choose fixed concentric balls $U'\Subset U$ centered at $0$ so that $x+rU\subset B\pth{x,\frac{r}{2}}$ for $x$ in the subchart. First, we define a metric $\wt{g}$ on $U$ by $\wt g(z)=g_{\e,n}(x+rz)$. From \eqref{bound of the derivative} we deduce
\begin{equation}\label{eq:metricrescale}
\begin{aligned}
    \l\dr_z^j\pth{(g-g_0)(x+r\,\cdot)}\r_{C^0(U)} & 
    \lesssim_{n,j} r^j\e^{1-j}\lesssim_{n,j}\e,\\
    \bra{\dr_z^j\wt g}_{\a,U} & 
    \lesssim \l\dr_z^{j+1}\wt g\r_{C^0(U)}\lesssim_{n,j}1,
\end{aligned}
\end{equation}
for all $j\geq 0$. In order to consider the rescaled operator, we introduce $\wt\rho(z)=\frac{\rho(x+rz)}{\rho(x)}$ and $\wt f_x(z)=\ffi(x)f(x+rz)$. In the rescaled coordinates the equation is
\begin{equation}\label{schauder rescaled equation}
    \wt\rho^{-1}\L_{\wt g}\pth{\wt{\rho}\L_{\wt g}^\star\pth{\wt f_x}} = r^4\ffi(x)(\rho^{-1}S_{\e,n})(x+r\cdot),
\end{equation}
where 
\begin{align*}
    S_{\e,n}\vcentcolon = \L_{g_{\e,n}}\pth{ \rho \L_{g_{\e,n}}^\star(f) }.
\end{align*}
In order to analyze \eqref{schauder rescaled equation}, we recall that near $\dr B$ the weights $\rho$ and $\phi$ (respectively introduced in \zcref{section linear setting} and \zcref{section nonlinear setting}) satisfy $\rho=e^{-\frac{1}{\operatorname{dist}_{g_0}(\cdot,\dr B)}}$ and $\phi=\operatorname{dist}_{g_0}(\cdot,\dr B)^2$. Therefore, for $0<r\leq\phi(x)$ and $y\in B\pth{x,\frac{\phi(x)}{2}}$ we have
\begin{align}
    \rho(y)&\asymp\rho(x),\qquad \phi(y)\asymp\phi(x),\qquad \ffi(y)\asymp\ffi(x),\label{eq:weightcomparison}\\
    \wt\rho&\asymp1,\qquad \l\wt\rho^{\pm1}\r_{C^{j,\a}(U)}\lesssim_j1 ,\label{eq:weightrescale}
\end{align}
for all $j\geq 0$.

\saut
We now write $\wt\rho^{-1}\L_{\wt g}\pth{\wt{\rho}\L_{\wt g}^\star\pth{\cdot}} =\sum_{|\beta|\leq4}a_\beta\dr_z^\beta$. By product rule, \eqref{eq:metricrescale}, and \eqref{eq:weightrescale}, it is straightforward to verify that 
\begin{align*}
    \max_{|\beta|\leq4}\l a_\beta\r_{C^{k,\a}(U)} \lesssim_{n,k}1,
\end{align*}
uniformly in $x,\e$. Moreover, the principal symbol of $\wt\rho^{-1}\L_{\wt g}\pth{\wt{\rho}\L_{\wt g}^\star\pth{\cdot}}$ is $(d-1)|\xi|_{\wt g}^4$, so that $\wt\rho^{-1}\L_{\wt g}\pth{\wt{\rho}\L_{\wt g}^\star\pth{\cdot}}$ is a uniformly elliptic linear fourth-order operator on $U$ with $C^{k,\a}(U)$-bounded coefficients. By the standard interior Schauder estimate (see for example~\cite[Appendix~A]{CEM}), we deduce from the rescaled equation \eqref{schauder rescaled equation} that
\begin{equation}\label{schauder interior}
    \l \wt f_x\r_{C^{k+4,\a}(U')}\leq C\pth{\l r^4\ffi(x)(\rho^{-1}S)(x+r\cdot)\r_{C^{k,\a}(U)}+\l \wt f_x\r_{L^2(U)}}.
\end{equation}
We are now going to undo the rescaling in each terms of \eqref{schauder interior} to obtain the $\e$-dependent estimate \eqref{schauder estimate}. First, the rescaled source satisfies
\begin{equation}\label{schauder rescaled source}
\begin{aligned}
    r^4\ffi(x)&\l(\rho^{-1}S_{\e,n})(x+r\,\cdot)\r_{C^{k,\a}(U)}
    \\&\lesssim_k r^4\ffi(x)\left(
   \sum_{j=0}^k r^j\l\nab^j(\rho^{-1}S_{\e,n})\r_{C^0\pth{B\pth{x,\frac{\phi(x)}{2}}}} +r^{k+\a}\bra{\nab^k(\rho^{-1}S_{\e,n})}_{\a,B\pth{x,\frac{\phi(x)}{2}}}
    \right)
    \\&\leq\left(\frac{r}{\phi(x)}\right)^4\l\rho^{-1}S_{\e,n}\r_{C^{k,\a}_{\phi,\phi^4\ffi}(B)}
    \\&=\e^4\l\rho^{-1}S_{\e,n}\r_{C^{k,\a}_{\phi,\phi^4\ffi}(B)}.
\end{aligned}
\end{equation}
Second, by \eqref{eq:weightcomparison}, the $L^2$ term satisfies
\begin{equation}\label{schauder rescaled L2}
\begin{aligned}
    \l\wt f_x\r_{L^2(U)}^2
    &=\ffi(x)^2r^{-d}\int_{x+rU}|f(y)|^2\,\d y \\
    &\lesssim\ffi(x)^2r^{-d}\rho(x)^{-1}\int_{x+rU}|f(y)|^2\rho(y)\,\dVol_{g_0}(y) \\
    &\leq \Bigl(\frac{\phi(x)}{r}\Bigr)^d\l f\r_{L^2_\rho(B)}^2
    \\&=\e^{-d}\l f\r_{L^2_\rho(B)}^2.
\end{aligned}
\end{equation}
Substituting~\eqref{schauder rescaled source} and~\eqref{schauder rescaled L2} back to~\eqref{schauder interior}, we already obtain
\begin{equation}\label{schauder rescaled estimate}
    \l\wt f_x\r_{C^{k+4,\a}(U')}\lesssim_{n,k}\e^4\l\rho^{-1}S_{\e,n}\r_{C^{k,\a}_{\phi,\phi^4\ffi}(B)}+\e^{-\frac{d}{2}}\l f\r_{L^2_\rho(B)}.
\end{equation}
To recover the weighted norm of $f$ on the LHS, rescale at each $y\in B\pth{x,\frac{\phi(x)}{2}}$. Since $\e\phi(y)\asymp r$ and $\ffi(y)\asymp\ffi(x)$, for $0\leq j\leq k+4$ we have
\begin{align}
    \ffi(x)\phi(x)^j|\nab^j f(y)|
    &\lesssim_k \Bigl(\frac{\phi(x)}{r}\Bigr)^j\sup_{p\in B}\l\wt f_p\r_{C^{k+4,\a}(U')} \nonumber\\&=\e^{-j}\sup_{p\in B}\l\wt f_p\r_{C^{k+4,\a}(U')}.\label{schauder pointwise derivatives}
\end{align}
Fix $c>0$ so that $B(y,cr)\subset y+\e\phi(y)U'$ for all $y\in B\pth{x,\frac{\phi(x)}{2}}$ and all $x\in B$. For distinct $y,y'$ in $B\pth{x,\frac{\phi(x)}{2}}$ we have
\begin{align}\label{schauder holder quotient}
    \ffi(x)\phi(x)^{k+4+\a}&\frac{\abs{\nab^{k+4}f(y)-\nab^{k+4}f(y')}}{\operatorname{dist}_{g_0}(y,y')^\a}\notag\\
    &\qquad\lesssim_k \sup_{p\in B}\l\wt f_p\r_{C^{k+4,\a}(U')}
    \begin{cases}
        \phi(x)^{k+4+\a}r^{-k-4-\a}, & \text{if $\operatorname{dist}_{g_0}(y,y')<cr$},\\
        \dfrac{2\phi(x)^{k+4+\a}r^{-k-4}}{\operatorname{dist}_{g_0}(y,y')^\a}, & \text{if $\operatorname{dist}_{g_0}(y,y')\geq cr$},
    \end{cases}\notag\\
    &\qquad\lesssim_k \e^{-k-4-\a}\sup_{p\in B}\l\wt f_p\r_{C^{k+4,\a}(U')}.
\end{align}
We bound the weighted norm of \zcref{section nonlinear setting} by~\eqref{schauder pointwise derivatives} and~\eqref{schauder holder quotient}, then substitute~\eqref{schauder rescaled estimate} in the second inequality to obtain
\begin{align*}
    \l f\r_{C^{k+4,\a}_{\phi,\ffi}(B)}
    &\lesssim_k \e^{-k-4-\a}\sup_{p\in B}\l\wt f_p\r_{C^{k+4,\a}(U')}\\
    &\lesssim_{n,k}\e^{-k-\a}\l\rho^{-1}S_{\e,n}\r_{C^{k,\a}_{\phi,\phi^4\ffi}(B)}+\e^{-k-4-\a-\frac{d}{2}}\l f\r_{L^2_\rho(B)},
\end{align*}
which concludes the proof of the lemma since $\e^{-k-\a}\leq \e^{-k-4-\a-\frac{d}{2}}$.
\end{proof}

The Schauder estimate allows us to promote the weak solutions of \eqref{Lg(h)=S} to strong solutions of \eqref{Lg(h)=S}, though with a loss in $\e$ (compare the constant in \eqref{estimate psi difference in B4} to the one in \eqref{H2 bound for psi}).

\begin{corollary}\label{corollary psi}
For fixed $n$ and sufficiently small $\e>0$, the map $\Psi_{\e,n}$ of \zcref{proposition:variational-solution} restricts to $\Psi_{\e,n}:\B_0\longrightarrow\B_4$ and satisfies:
\begin{itemize}
    \item For every $S\in\B_0$, the function $\Psi_{\e,n}(S)\in \B_4$ solves 
    \begin{align*}
        \L_{g_{\e,n}}\pth{\rho\L_{g_{\e,n}}^\star\pth{\Psi_{\e,n}(S)}}=S.
    \end{align*} 
    \item We have the bound
    \begin{equation}\label{estimate psi difference in B4}
        \l\Psi_{\e,n}(S_1)-\Psi_{\e,n}(S_2)\r_{\B_4}\leq C_n\e^{-\b_0}\l S_1-S_2\r_{\B_0},
    \end{equation}
    for every $S_1,S_2\in\B_0$ and for some $C_n>0$ independent of $\e$.
\end{itemize}
\end{corollary}

\begin{proof}
Set $f=\Psi_{\e,n}(S_1)-\Psi_{\e,n}(S_2)=\Psi_{\e,n}(S_1-S_2)$. The bound \eqref{H2 bound for psi} already implies $\l f \r_{H^2_\rho(B)}\lesssim \l S_1-S_2\r_{\B_0}$. Now, $f$ is solving
\begin{equation}\label{l'équation pour f}
    \L_{g_{\e,n}}\pth{\rho\L_{g_{\e,n}}^\star(f)}=S_1-S_2.
\end{equation}
By~\eqref{eq:weightcomparison} and~\eqref{eq:weightrescale} with $j=1$, on $B\pth{x,\frac{\phi(x)}{2}}$, the ratio $\rho(x)/\rho$ has uniformly bounded $C^0$ norm and Hölder seminorm after scaling by $\phi(x)$. Since $\phi^4\ffi\rho^{-1}=\phi^{4+d/2}\rho^{-\half}$, the Hölder product rule gives
\begin{equation}\label{schauder corollary source}
    \l\rho^{-1}(S_1-S_2)\r_{C^{0,\a}_{\phi,\phi^4\ffi}(B)}
    \lesssim \l S_1-S_2\r_{C^{0,\a}_{\phi,\phi^4\ffi\rho^{-1}}(B)}\leq \l S_1-S_2\r_{\B_0}.
\end{equation}
We apply~\eqref{schauder estimate} with $k=0$ to~\eqref{l'équation pour f}. By~\eqref{schauder corollary source} and $\l f \r_{H^2_\rho(B)}\lesssim \l S_1-S_2\r_{\B_0}$ we thus get
\begin{align*}
    \l f\r_{\B_4}
    &\lesssim_n \e^{-\b_0}\pth{\l\rho^{-1}(S_1-S_2)\r_{C^{0,\a}_{\phi,\phi^4\ffi}(B)}+\l f\r_{H^2_\rho(B)}}\\
    &\lesssim_n \e^{-\b_0}\pth{\l S_1-S_2\r_{\B_0}+\l f\r_{H^2_\rho(B)}}\\
    &\lesssim_n \e^{-\b_0}\l S_1-S_2\r_{\B_0}.
\end{align*}
This proves~\eqref{estimate psi difference in B4}. Taking $S_2=0$ gives $\Psi_{\e,n}(S_1)\in\B_4$.
\end{proof}

\subsection{Proof of \texorpdfstring{\zcref{thm:local}}{}}\label{section nonlinear iteration}

In this section, we conclude the proof of \zcref{thm:local} by constructing a smooth $h_{\e,n}$ supported in $\overline{B}$, of $C^0$ norm of size at most $\e$, and such that \eqref{equation for remainder} holds. The tensor $h_{\e,n}$ is sought under the form $\rho \L_{g_{\e,n}}^\star(f_{\e,n})$, where the function $f_{\e,n}$ is a fixed point of the map $\Phi_{\e,n}:\B_4\longrightarrow\B_4$ defined by
\begin{align}\label{the solution map}
    \Phi_{\e,n}(f) \vcentcolon =  \Psi_{\e,n} \pth{ - (\R(g_{\e,n}) - \wh{\ka}) - \NL_{g_{\e,n}}\pth{ \rho \L_{g_{\e,n}}^\star(f)} } ,
\end{align}
where $\Psi_{\e,n}$ is the map from \zcref{corollary psi}. In \zcref{section nonlinear terms} and \zcref{section fixed point}, we estimate the nonlinear terms $\NL_{g_{\e,n}}\pth{ \rho \L_{g_{\e,n}}^\star(f)}$ and then show the existence of a fixed point $f_{\e,n}$ for $\Phi_{\e,n}$ in a particular ball of $\B_4$. The final properties of $h_{\e,n}\vcentcolon=\rho \L_{g_{\e,n}}^\star(f_{\e,n})$ are proved in \zcref{section properties of the fixed point}.

\subsubsection{Estimating the nonlinear terms}\label{section nonlinear terms}

The following lemma gathers estimates for the nonlinear terms from the scalar curvature linearized at $g_{\e,n}$.

\begin{lemma}
    For every $n\in\mathbb{N}$, there exists $C_n>0$ such that for every $\e>0$ we have
    \begin{align}\label{bound on NL}
        \l \NL_{g_{\e,n}}\pth{ \rho \L_{g_{\e,n}}^\star(f)}  \r_{\B_0} & \leq C_n \e^{-7-3\a} \l f \r_{\B_4}^2,
    \end{align}
    for every $f\in\B_4$. Moreover
    \begin{equation}\label{bound on diff NL}
    \begin{aligned}
        &\l \NL_{g_{\e,n}}\pth{ \rho \L_{g_{\e,n}}^\star(f_1)} - \NL_{g_{\e,n}}\pth{ \rho \L_{g_{\e,n}}^\star(f_2)}  \r_{\B_0} 
         \leq C_n \e^{-7-3\a} \pth{\l f_1\r_{\B_4} + \l f_2 \r_{\B_4}} \l f_1-f_2 \r_{\B_4},
    \end{aligned}
    \end{equation}
    for every $f_1,f_2\in \B_4$.
\end{lemma}

\begin{proof}
    If $g$ is any Riemannian metric and $h$ is a symmetric 2-tensor small enough in $\B_2$ so that $g+h$ is still a metric, then from the schematic expression $\R(g)=g^2\dr^2g + g^3(\dr g)^2$ we get
    \begin{align*}
        \abs{\NL_g(h)} & \lesssim \abs{g h \dr^2 h} + \abs{h^2 \pth{\dr^2 g + \dr^2 h}} + \abs{g^3(\dr h)^2} + \abs{g^2 h \dr h \pth{ \dr h + \dr g}}
         + \abs{(gh^2+h^3)\pth{\dr g + \dr h}^2},
    \end{align*}
    where for simplicity we don't distinguish between coefficients of a metric or its inverse. Applied to $g=g_{\e,n}$ and using \eqref{bound of the derivative}, we see that the worse term is $\dr^2g_{\e,n}$, giving a $\e^{-1-\a}$ factor when estimated in $C^{0,\a}$ norm. As in \cite[Section 3.5]{CEM}, we thus obtain
    \begin{align}\label{NL(h)}
         \l \NL_{g_{\e,n}}\pth{ h }  \r_{\B_0} & \lesssim \e^{-1-\a} \l h \r_{\B_2}^2,
    \end{align}
    for every $h\in \B_2$. Moreover, we have schematically 
    \begin{align*}
        \abs{\L_g^\star(f)} & \lesssim \abs{\pth{ 1 + g^2 }\pth{\dr^2 f + g\dr g \dr f }} + \abs{f \Ric(g) },
    \end{align*}
    so that, when applied to $g=g_{\e,n}$, the worse term is again the Ricci tensor (recall \eqref{bound of the ricci}). Therefore, we end up with 
    \begin{align}\label{norme de Lstar}
        \l \rho \L_{g_{\e,n}}^\star(f) \r_{\B_2} & \lesssim \e^{-3-\a} \l f \r_{\B_4},
    \end{align}
    for every $f\in\B_4$. Combining \eqref{NL(h)} and \eqref{norme de Lstar} gives \eqref{bound on NL}. Finally, similarly as above we can obtain
    \begin{align}\label{diff NL}
        \l \NL_{g_{\e,n}}(h_1) - \NL_{g_{\e,n}}(h_2) \r_{\B_0} \lesssim \e^{-1-\a} \pth{ \l h_1 \r_{\B_2} + \l h_2 \r_{\B_2} } \l h_1 - h_2 \r_{\B_2},
    \end{align}
    which, combined with \eqref{norme de Lstar}, gives \eqref{bound on diff NL} and concludes the proof of the lemma.
\end{proof}

\subsubsection{Existence of the fixed point}\label{section fixed point}

For $D>0$ to be chosen later, we consider the following ball of $\B_4$:
\begin{align*}
    \BB_{D,\e,n} = \enstq{f \in \B_4}{ \l f \r_{\B_4}\leq D \e^{n+1 -\a- \b_0} }.
\end{align*}

\begin{lemma}\label{lemma fixed point}
    There exists $n\in\mathbb{N}$, $D,\e_0>0$ depending on $n$ such that for every $0<\e\leq \e_0$, the map $\Phi_{\e,n}$ admits a unique fixed point $f_{\e,n}\in\BB_{D,\e,n}$.
\end{lemma}

\begin{proof}
Let $f\in \BB_{D,\e,n}$, from \eqref{the solution map} and \eqref{estimate psi difference in B4}, we get
\begin{align*}
    \l \Phi_{\e,n}(f) \r_{\B_4} \lesssim \e^{-\b_0} \pth{ \l \R(g_{\e,n}) - \wh{\ka} \r_{\B_0} + \l \NL_{g_{\e,n}}\pth{ \rho \L^\star_{g_{\e,n}}(f) } \r_{\B_0} } .
\end{align*}
Recall that $\mathrm{supp}\pth{\R(g_{\e,n}) - \wh{\ka}}\subset \mathrm{supp}(\chi)$, so that \eqref{bound of the error} implies $\l \R(g_{\e,n}) - \wh{\ka} \r_{\B_0}\lesssim \e^{n+1-\a}$. Therefore, using in addition \eqref{bound on NL} and the definition of the ball $\BB_{D,\e,n}$, there exists $C_n>0$ such that for all $f\in \BB_{D,\e,n}$ we have
\begin{align*}
    \l \Phi_{\e,n}(f) \r_{\B_4} & \leq C_n  \e^{n+1-\a-\b_0} + C_n D^2  \e^{2n - 3\b_0 - 5-5\a }
    \\& = D \e^{n+1-\a-\b_0}   \frac{C_n}{D} \pth{  1 +  D^2  \e^{n - 2\b_0  - 6-4\a  } }
\end{align*}
We now choose $n$ such that $n>2\b_0+6+4\a$ (which also implies $n+1-\a-\b_0>0$), $D$ such that $D\geq 4C_n$ and then $\e$ small enough such that $D^2  \e^{n - 2\b_0  - 6 -4\a  }\leq 1$. With these choices, we have $\l \Phi_{\e,n}(f) \r_{\B_4}\leq \half D \e^{n+1-\a-\b_0} $, i.e. $\Phi_{\e,n}\pth{ \BB_{D,\e,n} } \subset \BB_{D,\e,n} $. Moreover, using successively \eqref{the solution map}, \eqref{estimate psi difference in B4} and \eqref{bound on diff NL}, we obtain the existence of $C'_n>0$ such that for all $f_1,f_2\in \BB_{D,\e,n}$ we have
    \begin{align*}
        \l \Phi_{\e,n}(f_1) - \Phi_{\e,n}(f_2) \r_{\B_4} & \leq C'_n \e^{n  - 2\b_0 - 6-4\a } \l f_1 - f_2 \r_{\B_4}.
    \end{align*}
Since $n>2\b_0 + 6+4\a$, we can choose $\e$ small enough such that $C'_n \e^{n  - 2\b_0 - 6-4\a }\leq \half$, thus making the map $\Phi_{\e,n}$ a contraction from $\BB_{D,\e,n}$ to itself. The Banach fixed point theorem thus implies the existence of a unique $f_{\e,n}\in \BB_{D,\e,n}$ such that $\Phi_{\e,n}(f_{\e,n})=f_{\e,n}$.
\end{proof}

\subsubsection{Properties of $h_{\e,n}$}\label{section properties of the fixed point}

In view of the definition \eqref{the solution map} of the map $\Phi_{\e,n}$, the function $f_{\e,n}$ provided by \zcref{lemma fixed point} is such that $h_{\e,n} \vcentcolon = \rho \L_{g_{\e,n}}^\star(f_{\e,n})$ is solving
\begin{align}\label{equation satisfaite par h}
    \R\pth{ g_{\e,n} + h_{\e,n} } = \wh{\ka}.
\end{align}
Moreover, since the weight $\phi^{2+\frac{d}{2}}\rho^{-\half}$ is bounded away from zero near the boundary $\dr B$, we have the embedding $\B_2 \subset C^0(B)$ so that, 
\begin{align*}
\l  h_{\e,n}  \r_{C^0(B)} \lesssim \l  h_{\e,n}  \r_{\B_2} \lesssim \e^{-3-\a} \l  f_{\e,n}  \r_{\B_4} \lesssim \e^{n-2-2\a-\b_0},  
\end{align*}
where we also used \eqref{norme de Lstar} and the definition of $\mathbf{B}_{D,\e,n}$. Therefore, since in the proof of \zcref{lemma fixed point} the integer $n$ is chosen in a way implying $n-2-2\a-\b_0\geq 1$, the estimate \eqref{bound of the derivative} implies
\begin{align}\label{final bound}
    \l g_{\e,n} + h_{\e,n} - g_0 \r_{C^0(B)} & \lesssim \e + \e^{n-2-2\a-\b_0} \lesssim \e.
\end{align}
In order to conclude the proof of \zcref{thm:local}, it only remains to prove that $h_{\e,n}$, when extended by zero to $M\setminus B$, remains smooth. Since for all $k\geq 2$ we have $\phi^{k + \frac{d}{2}}\rho^{-\half}\gtrsim \rho^{-\frac{1}{3}}$, a tensor $h$ which belongs to $C^{k-2,\a}_{\phi,\phi^{2+\frac{d}{2}}\rho^{-\half}}(B)$ for all $k\geq 2$ is smooth on $B$ and accross $\dr B$, and in particular it defines a smooth tensor on $M$ if extended by zero on $M\setminus B$. Therefore, it only remains to prove $h_{\e,n}\in C^{k-2,\a}_{\phi,\phi^{2+\frac{d}{2}}\rho^{-\half}}(B)$ for all $k \geq 2$. In view of $h_{\e,n}  = \rho \L_{g_{\e,n}}^\star(f_{\e,n})$ and
\begin{align*}
    \l \rho \L_{g_{\e,n}}^\star(f) \r_{C^{k-2,\a}_{\phi,\phi^{2+\frac{d}{2}}\rho^{-\half}}(B)} \leq C(\e,k) \l f \r_{C^{k,\a}_{ \phi,\phi^{\frac{d}{2}}\rho^\half }(B)},
\end{align*}
for some $C(\e,k)>0$ depending on $\e$ and $k$, it only remains to prove $f_{\e,n}\in C^{k,\a}_{\phi,\phi^{\frac{d}{2}}\rho^{\half}}(B)$ for all $k \geq 2$. For this, we do as in \cite[Section 3.7]{CEM} and use the equation that $f_{\e,n}$ satisfies, which according to \eqref{equation satisfaite par h} and \eqref{Q(g) et S(g)}, reads
\begin{align}\label{equation QL pour f}
    \mathcal{P}_{\e,n} ( f_{\e,n} ) & = \rho^{-1}\pth{- \pth{ \R(g_{\e,n}) - \wh{\ka} } + \mathcal{S}_{\e,n}},
\end{align}
where the operator is
\begin{align*}
    \mathcal{P}_{\e,n}(v) & \vcentcolon = \rho^{-1}\pth{ g_{\e,n} + h_{\e,n} }^{ij} \pth{ g_{\e,n} + h_{\e,n} }^{k\ell} \pth{\dr_k \dr_i (\rho \L_{g_{\e,n}}^\star(v))_{j\ell}  -  \dr_k \dr_\ell (\rho \L_{g_{\e,n}}^\star(v))_{ij}} ,
\end{align*}
and the source is
\begin{align*}
    \mathcal{S}_{\e,n} & \vcentcolon =  \pth{g_{\e,n}^{ij} g_{\e,n}^{k\ell} - \pth{ g_{\e,n} + h_{\e,n} }^{ij} \pth{ g_{\e,n} + h_{\e,n} }^{k\ell} } \pth{\dr_k \dr_i (g_{\e,n})_{j\ell}  -  \dr_k \dr_\ell (g_{\e,n})_{ij}}
    \\&\quad + \S(g_{\e,n}) - \S\pth{ g_{\e,n} + h_{\e,n} } .
\end{align*}
The existing $C^0$ smallness of $h_{\e,n}$ ensures uniform ellipticity of $\mathcal{P}_{\e,n}$. Since $\mathcal{S}_{\e,n}$ only involves derivatives of $f_{\e,n}$ up to order 3, and since one can prove an \textit{a priori} weighted Schauder estimate for $\mathcal{P}_{\e,n}$ as we did in \zcref{lemma:schauder}, the equation \eqref{equation QL pour f} allows us to bootstrap the regularity of $f_{\e,n}$. We thus indeed get $f_{\e,n}\in C^{k,\a}_{\phi,\phi^{\frac{d}{2}}\rho^{\half}}(B)$ for all $k$, which proves that $h_{\e,n}$ is smooth on $M$ when extended by zero outside of $B$. In conclusion, we have constructed $g_{\e,n}$ and $h_{\e,n}$ so that they solve \eqref{equation satisfaite par h}, they are smooth on $M$ and satisfy $ \l g_{\e,n} + h_{\e,n} - g_0 \r_{C^0(M)}\lesssim \e$, and $g_{\e,n}+h_{\e,n}=g_0$ on $M\setminus B$. This concludes the proof of \zcref{thm:local}.

\section{Proof of \texorpdfstring{\zcref{thm:burnett}}{}}\label{section proof burnett}

We first deduce from \zcref{thm:local} the following corollary, which differs from \zcref{thm:burnett} only by of the strictness of the inequality.

\begin{corollary}\label{coro:strict}
    Let $M$ be a connected manifold of dimension $d\geq3$ without boundary and $\ka$ a smooth scalar function on $M$. For every smooth Riemannian metric $g_0$ on $M$ such that $\R(g_0)>\ka$ and every $\e>0$, there exists a smooth Riemannian metric $g_\e$ on $M$ satisfying
    \begin{align*}
        \R(g_\e) & =\ka, 
        \\ \l g_\e-g_0 \r_{C^0(M)} & \leq\e,
    \end{align*}
    where the $C^0$ norm is defined with respect to $g_0$. Moreover, if $g_0$ is complete, then $g_\e$ can be chosen to be complete as well.
\end{corollary}

\begin{proof}
    Let $0<\e<1$ and $g_0$ be such that $\R(g_0)> \ka$. Consider coordinate balls $B_i'\Subset B_i\subset M$, with $(B_i)_{i\geq 1}$ locally finite, $\bigcup_{i\geq 1} B_i'=M$, and $\overline{B_i}$ contained in larger charts. On each $B_i$, consider $\chi_i\in C_c^\infty(B_i)$ (extended by zero to $M$) as in \zcref{thm:local}. They can be chosen so that $\sum_{i\geq 1}\chi_i^2>0$ on $M$. We define inductively a sequence of smooth metrics $(\wh{g}_n)_{n\geq 0}$ on $M$, starting with $\wh{g}_0\vcentcolon=g_0$, in the following way: if $\wh{g}_{i-1}$ is defined for some $i\geq 1$, on $\overline{B_i}$ we have
\begin{align*}
    \R(\wh{g}_{i-1})-\pth{\R(\wh{g}_{i-1})-\frac{\R(g_0)-\ka}{\sum_{j\geq 1}\chi_j^2}} & = \frac{\R(g_0)-\ka}{\sum_{j\geq 1}\chi_j^2}
    \\& \geq\min_{\overline{B_i}}\frac{\R(g_0)-\ka}{\sum_{j\geq 1}\chi_j^2}
    \\& >0,
\end{align*}
where we used the global assumption $\R(g_0)> \ka$. Therefore, we can apply \zcref{thm:local} and get the existence of a smooth metric $\wh{g}_i$ on $M$ such that
\begin{equation}\label{induction sur widehat g i}
\begin{aligned}
    \R(\wh{g}_i) & = \R(\wh{g}_{i-1})  - \chi_i^2 \pth{\R(\wh{g}_{i-1})-\pth{\R(\wh{g}_{i-1})-\frac{\R(g_0)-\ka}{\sum_{j\geq 1}\chi_j^2}}},
    \\ \l \wh{g}_i-\wh{g}_{i-1} \r_{C^0(B_i)} & < 2^{-i-3}\e,
    \\ \wh{g}_i & =\wh{g}_{i-1}\quad\text{on }M\setminus B_i,
\end{aligned}
\end{equation}
where the $C^0$ norm is defined with respect to $\wh{g}_{i-1}$. By induction,
\begin{align*}
    \wh{g}_{i-1} &\leq \pth{1+\sum_{j=1}^{i-1}2^{-j-2}\e}g_0 \leq 2g_0,\\
    \l\wh{g}_i-\wh{g}_{i-1}\r_{C^0(M,g_0)} &\leq 2\l\wh{g}_i-\wh{g}_{i-1} \r_{C^0(B_i,\wh{g}_{i-1})} <2^{-i-2}\e.
\end{align*}
By local finiteness of $(B_i)_{i\geq 1}$, the sequence $(\wh{g}_i)_{i\geq 0}$ stabilizes near each point and thus admits a strong smooth limit denoted $g_\e$ which satisfies
\begin{align*}
    \l g_\e - g_0 \r_{C^0(M)} & \leq \sum_{i\geq 1} \l \wh{g}_i-\wh{g}_{i-1} \r_{C^0(M)}
    \\& \leq \sum_{i\geq 1} 2^{-i-2}\e
    \\& = \frac{\e}{4}.
\end{align*}
Therefore,
\begin{align*}
    \pth{1-\frac{\e}{4}}g_0 \leq g_\e \leq \pth{1+\frac{\e}{4}}g_0.
\end{align*}
Thus $g_\e$ is complete if $g_0$ is complete. Moreover, the curvature condition in \eqref{induction sur widehat g i} on $\wh{g}_i$ above rewrites 
\begin{align*}
    \R(\wh{g}_i)  - \R(\wh{g}_{i-1}) = -\frac{\chi_i^2}{\sum_{j\geq 1}\chi_j^2}\pth{\R(g_0)-\ka}.
\end{align*}
Summing these identities and substracting $\ka$ gives
\begin{align*}
    \R(\wh{g}_n) - \ka & = \frac{\sum_{i\geq n+1}\chi_i^2}{\sum_{j\geq 1}\chi_j^2} (\R(g_0)-\ka).
\end{align*}
Since by local finiteness both sequences $(\wh{g}_n)_{n\geq 0}$ and $(\sum_{j= 1}^n\chi_j^2)_{n\geq 0}$ stabilize near each point, we conclude that $\R(g_\e)=\ka$, as desired.
\end{proof}

Deducing \zcref{thm:burnett} from \zcref{coro:strict} can be done with the following lemma.

\begin{lemma}\label{lemma:pushing up scalar curvature}
    Let $M$ be a connected manifold of dimension $d\geq3$ without boundary and $\ka$ a smooth scalar function on $M$. For every smooth Riemannian metric $g_0$ on $M$ such that $\R(g_0)\geq\ka$ and $\R(g_0)\not\equiv\ka$ and for every $\e>0$, there exists a smooth Riemannian metric $g_\e$ on $M$ satisfying
    \begin{align*}
        \R(g_\e) & >\ka, 
        \\ \l g_\e-g_0 \r_{C^0(M)} & \leq\e,
    \end{align*}
    where the $C^0$ norm is defined with respect to $g_0$. Moreover, if $g_0$ is complete, then $g_\e$ can be chosen to be complete as well.
\end{lemma}

\begin{proof}
Let $\e>0$ be sufficiently small. We first approximate $g_0$ by another metric satisfying the same bound but with non constant scalar curvature. For this, choose two connected coordinate open balls $U$ and $V$ in $M$ such that $U\Subset V\Subset\{\R(g_0)>\ka\}$\footnote{If $U$ and $V$ are two open subsets of a Riemannian manifold, $U\Subset V$ means that $\overline{U}\subset V$.}, distinct points $p,q\in U$ and $\psi\in C_c^\infty(U)$, vanishing in a neighborhood of $q$, such that
\begin{align*}
\psi(p) & =0, \qquad \d\psi(p)=0, \qquad \De_{g_0}\psi(p)=1.
\end{align*}
Such a function $\psi$ can be obtained by cutting off $\frac{|x|^2}{2d}$ in $g_0$-normal coordinates at $p$, with support avoiding $q$.  For $t>0$, we consider $\wt{g}_0=e^{2t\psi}g_0$, which satisfies 
\begin{align*}
    \R(\wt{g}_0) & =e^{-2t\psi}\pth{\R(g_0)-2(d-1)t\De_{g_0}\psi-(d-1)(d-2)t^2|\d\psi|_{g_0}^2},
\end{align*}
so that
\begin{align*}
    \R(\wt{g}_0)(p)-\R(\wt{g}_0)(q) & =\R(g_0)(p)-\R(g_0)(q)-2(d-1)t,
\end{align*}
and
\begin{align*}
    \R(\wt{g}_0) - \ka -  \pth{\R(g_0) - \ka} & = \pth{ e^{-2t\psi} - 1 }\R(g_0) 
     - (d-1) e^{-2t\psi}t\pth{2\De_{g_0}\psi + (d-2)t|\d\psi|_{g_0}^2}.
\end{align*}
These two formulas show that by choosing $t$ small enough, the metric $\wt{g}_0$ satisfies the following properties:
\begin{align*}
    &\text{ $\R(\wt{g}_0)_{|U}$ is non constant},
    \\ & \R(\wt{g}_0)  \geq\ka\quad\text{on }M,
    \\ & \R(\wt{g}_0)>\ka\quad\text{on }V,
    \\ & \l \wt{g}_0-g_0 \r_{C^0(M)} <\frac{\e}{8}.
\end{align*}
We now consider $(\zeta_i)_{i\geq 0}$ a locally finite family of nonnegative functions\footnote{A family of functions is locally finite if the family of their supports is locally finite.} $\zeta_i \in C_c^\infty\pth{M\setminus\overline U}$ such that $M\setminus V \subset \bigcup_{i\geq 1}\{\zeta_i>0\}$. We will construct by induction a particular sequence of smooth metrics $(\wt{g}_i)_{i\geq 0}$, starting with the $\wt{g}_0$ constructed above, such that $\R(\wt{g}_{i})_{|U}  =\R(\wt{g}_0)_{|U}$. Fix $0<\a<1$. For $i\geq1$, suppose that $\wt{g}_{i-1}$ is smooth and satisfies this property. Choose a connected relatively compact smooth domain $\Omega_i$ and a nonempty open set $\Omega_i^0$ such that
\begin{align*}
\overline U\cup\operatorname{supp}\zeta_i&\subset\Omega_i\Subset M,
&\operatorname{supp}\zeta_i&\subset\Omega_i^0\Subset\Omega_i.
\end{align*}
Since $\R(\wt{g}_0)_{|U}$ is non constant, so is $\R(\wt{g}_{i-1})_{|U}$, and \cite[Proposition 2.1]{CEM} gives the no-kernel condition on $\Omega_i$. We can thus apply \cite[Theorem 1.2]{CEM} with
\begin{align*}
(\Omega,\Omega_0)&=(\Omega_i,\Omega_i^0),
& (n,k)&=(d,i+4),\\
g_0=g&=\wt{g}_{i-1}|_{\overline{\Omega_i}},
& (\si,\tau)&=(\e_i\zeta_i,0),
\end{align*}
so the neighborhood condition holds. The output $\gamma$ defines a smooth metric $\wt{g}_i$ on $M$, equal to $\gamma$ on $\Omega_i$ and to $\wt{g}_{i-1}$ on $M\setminus\Omega_i$, with $\operatorname{supp}(\wt{g}_i-\wt{g}_{i-1})\Subset\Omega_i$. After comparing norms with respect to our original $g_0$, there are constants $\de_i>0$ and $C_i\geq1$, independent of $\e_i$, such that
\begin{align*}
\l\wt{g}_i-\wt{g}_{i-1}\r_{C^{i+2,\a}\pth{\overline{\Omega_i},g_0}}
&\leq C_i\e_i\l\zeta_i\r_{C^{i,\a}\pth{\overline{\Omega_i},g_0}},
\end{align*}
provided $\e_i$ is small enough to ensure $\e_i\l\zeta_i\r_{C^{i,\a}\pth{\overline{\Omega_i},g_0}}<\de_i$. We therefore have
\begin{align*}
    \l\wt{g}_i-\wt{g}_{i-1}\r_{C^0(M,g_0)}
    &\leq\l\wt{g}_i-\wt{g}_{i-1}
        \r_{C^i\pth{\overline{\Omega_i},g_0}}\\
    &\leq\l\wt{g}_i-\wt{g}_{i-1}
        \r_{C^{i+2,\a}\pth{\overline{\Omega_i},g_0}}\\
    &\leq C_i\e_i\l\zeta_i
        \r_{C^{i,\a}\pth{\overline{\Omega_i},g_0}}.
\end{align*}
Choosing $\e_i>0$ so that
\begin{align*}
\e_i\l\zeta_i\r_{C^{i,\a}\pth{\overline{\Omega_i},g_0}}
&<\min\left(\de_i,\frac{2^{-i-3}\e}{C_i},\frac{2^{-i}}{C_i}\right),
\end{align*}
we thus obtain a smooth metric $\wt{g}_i$ satisfying
\begin{align*}
    \wt{g}_{i|M\setminus\Omega_i} & =\wt{g}_{i-1|M\setminus\Omega_i},
    \\ \R(\wt{g}_i) & =\R(\wt{g}_{i-1})+\e_i\zeta_i,
    \\ \l\wt{g}_i-\wt{g}_{i-1}\r_{C^0(M)} & <2^{-i-3}\e,
    \\ \l\wt{g}_i-\wt{g}_{i-1}\r_{C^i\pth{\overline{\Omega_i},g_0}} & <2^{-i}.
\end{align*}
Since $\zeta_{i|U}=0$, we still have $\R(\wt{g}_i)_{|U}=\R(\wt{g}_0)_{|U}$, and the induction can go on\footnote{Note that the metric itself need not remain unchanged on $U$.}. 

\saut
By construction, for every integer $m\geq0$ and $i\geq\max\{1,m\}$, we have
\begin{align*}
    \l\wt{g}_i-\wt{g}_{i-1}\r_{C^m(M,g_0)}
    &=\l\wt{g}_i-\wt{g}_{i-1}
        \r_{C^m\pth{\overline{\Omega_i},g_0}}\\
    &\leq\l\wt{g}_i-\wt{g}_{i-1}
        \r_{C^i\pth{\overline{\Omega_i},g_0}}
    \\& <2^{-i},
\end{align*}
which shows that the sequence $(\wt{g}_i)_{i\geq 0}$ has a strong smooth limit, denoted $g_\e$, satisfying 
\begin{align*}
\l g_\e-g_0 \r_{C^0(M)} & \leq\l \wt{g}_0-g_0 \r_{C^0(M)}+\sum_{i\geq1}\l \wt{g}_i-\wt{g}_{i-1} \r_{C^0(M)} 
\\& <\frac{\e}{8}+\sum_{i\geq1}2^{-i-3}\e
\\& =\frac{\e}{4},
\end{align*}
showing also that $g_\e$ is positive definite. Moreover, this also implies
\begin{align*}
    \pth{1-\frac{\e}{4}}g_0 & \leq g_\e\leq\pth{1+\frac{\e}{4}}g_0,
\end{align*}
which shows that $g_\e$ is complete if $g_0$ is complete. Finally, local finiteness of the $\zeta_i$'s gives
\begin{align*}
\R(g_\e)-\ka & =\R(\wt{g}_0)-\ka+\sum_{i\geq1}\e_i\zeta_i.
\end{align*}
The first term is positive on $V$, and the covering property gives positivity on $M\setminus V$ of the second one, so that $\R(g_\e)-\ka >0$ on $M$.
\end{proof}

We can now deduce \zcref{thm:burnett} from \zcref{coro:strict}. Note that Gromov's stability result from \cite{gromov} already prove the direct inclusions in \eqref{density 1}-\eqref{density 2}, so that it only remains to prove the reverse inclusions. For that, let $g_0$ be such that $\R(g_0)\geq \ka$. If $\R(g_0)\equiv \ka$ there is nothing to be proved so we assume $\R(g_0)\not\equiv \ka$. For $\e$ small enough, \zcref{lemma:pushing up scalar curvature} gives the existence of a smooth $g'_\e$ such that $\R(g'_\e)>\ka$ and $\l g'_\e-g_0 \r_{C^0(M)}\leq \e$, where the $C^0$ norm is defined with $g_0$. We can thus apply \zcref{coro:strict} to this $g'_\e$ and get the existence of a smooth $g_\e$ such that $\R(g_\e)=\ka$ and $\l g_\e-g'_\e \r_{C^0(M)}\leq \e$, where the $C^0$ norm is defined with $g'_\e$. By the triangle inequality and since $g'_\e$ is $C^0$-close to $g_0$, we have $\l g_\e-g_0 \r_{C^0(M)}\leq C\e$ for some $C>0$ universal, and where the $C^0$ norm is defined with $g_0$. This proves \eqref{density 1}, while \eqref{density 2} follows from the completeness statements in both \zcref{coro:strict} and \zcref{lemma:pushing up scalar curvature}. This concludes the proof of \zcref{thm:burnett}.

\section{Proof of \texorpdfstring{\zcref{thm:KW}}{}}\label{section proof KW}

Recall that $\R(g_0)\equiv c$ on the open ball $B\subset M$. Given $f\in C_c^\infty(B)$, we want to construct a smooth metric $\wh g$ satisfying~\eqref{prescription}, namely
\[\R(\wh g)=c+f\quad\text{on }B,\qquad \mathrm{supp}(\wh g-g_0)\Subset B.\]
The main observation is that, for a metric $g$ with $\R(g)\geq c$ on $B$ and $\mathrm{supp}(g-g_0)\Subset B$, it suffices to have $\max_B(\R(g)-c)>\min_B f$. From this alone, a conformal deformation followed by a diffeomorphism produces a metric whose scalar curvature is at least $c+f$ on $B$, and \zcref{thm:local} then yields equality.

\begin{lemma}\label{lemma claim}
The prescription problem \eqref{prescription} is solvable for a given $f\in C^\infty_c(B)$ if there exists a metric $g$ with $\mathrm{supp}(g-g_0)\Subset B$ such that
\begin{equation}\label{prescription-reduction}
    \R(g)\geq c,\qquad \max_B(\R(g)-c)>\min_B f.
\end{equation}
\end{lemma}

\begin{proof}
We identify $B$ with $\mathbb R^d$ to center the origin at a maximum of $\R(g)-c$ and rescale so that $\mathrm{supp}(g-g_0)\cup\mathrm{supp}(f)\Subset B_1$. By~\eqref{prescription-reduction} and continuity, there exists $0<a<1$ such that 
\[\min_{\overline B_a}\R(g)>c+\min_B f,\]
see \zcref{fig:prescription1}.

\begin{figure}[H]
\centering
\definecolor{curveblue}{RGB}{8,87,136}
\definecolor{curvered}{RGB}{183,68,28}
\begin{tikzpicture}[x=2.42cm,y=1.27cm,font=\small,inner sep=0pt]

\begin{scope}
  \node[right,curveblue] at (-.49,1.78) {$\R(g)-c$};
  \fill[curveblue!10] (-.523,-.605) rectangle (.523,1.51);
  \foreach \x in {-.523,.523}{
    \draw[gray,dotted] (\x,-.64) -- (\x,1.51);
    \fill[curveblue] (\x,.0664) circle (1pt);
  }
  \node at (-.523,-.76) {$-a$};
  \node at (.523,-.76) {$a$};
  \node[curveblue] at (0,1.38) {$\overline B_a$};
  \draw[curveblue!65] (-.523,1.37) -- (-.15,1.37) (.15,1.37) -- (.523,1.37);
  \draw[curveblue,dotted] (-.523,.0664) -- (.523,.0664);
  \draw[curveblue,very thick] (-1,0) -- (-.736,0)
    .. controls (-.423,0) and (-.365,.355) .. (0,.355)
    .. controls (.365,.355) and (.423,0) .. (.736,0) -- (1,0);
  \fill[curveblue] (0,.355) circle (1.3pt);
  \node[curveblue] at (-.02,1.06) {$\max_B(\R(g)-c)$};
  \draw[curveblue] (0,.9) -- (0,.42);
  \fill[curvered] (-.114,-.52) circle (1.3pt);
  \node[right,curvered,font=\footnotesize] at (.566,-.435) {$\min_B f$};
  \draw[curvered] (.524,-.44) -- (-.036,-.512);
  \node[font=\footnotesize] at (0,-1.14) {$\R(g)\geq c,\quad\max_B(\R(g)-c)>\min_B f$};
  \node at (0,-1.48) {$\min_{\overline B_a}\R(g)>c+\min_B f$};
\end{scope}
 \begin{scope}
    \draw[curveblue,very thick] (-.78,1.78) -- (-.55,1.78);
    \draw[curvered,thick,dashed] (.37,1.78) -- (.61,1.78);
    \node[right,curvered] at (.67,1.78) {$f$};
    \draw[gray,thin] (-1.04,0) -- (1.04,0);
    \foreach \x in {-1,0,1}{
      \draw[gray,dotted] (\x,0) -- (\x,-.64);
      \node at (\x,-.76) {$\x$};
    }
    \draw[curvered,thick,dashed] (-1,0) -- (-.635,0)
    .. controls (-.55,0) and (-.556,.77) .. (-.422,.77)
    .. controls (-.276,.77) and (-.295,-.52) .. (-.114,-.52)
    .. controls (.111,-.52) and (.101,.90) .. (.304,.90)
    .. controls (.49,.90) and (.48,0) .. (.591,0) -- (1,0);
  \end{scope}
\end{tikzpicture}
\caption{Initial metric}
\label{fig:prescription1}
\end{figure}

\smallskip
\noindent\textit{Conformal deformation.} Our first goal is to raise the scalar curvature above $c+\max_B f$ near $\partial B_a$ while preserving the strict inequality on $\overline B_a$. 

To control the change in scalar curvature near $\partial B_1$, fix $0<\varepsilon<1$ and define
\[
    \rho=1-|x|^2,\qquad \delta=\varepsilon e^{-\frac{1}{\rho}},\qquad
    \chi=e^{-\frac{1}{\delta}},\qquad v=(\rho^2\delta\chi)^2,
\]
on $B_1$, extending $\delta$, $\chi$ and $v$ smoothly by zero outside $B_1$. Since $\rho^2\delta\chi'=\chi$, differentiating with respect to $\rho$ gives
\begin{align*}
    \frac{v'}{\chi^2}=O(\varepsilon),\qquad
    \frac{v''}{\chi^2}=4+O(\varepsilon).
\end{align*}
Consider the conformal metric $h=e^{-2P(v)}g$, where $P$ is a smooth convex function with $P(t)=t$ near zero and $1\leq P'\leq2$. Using $0\leq P(v)\leq2v$, the conformal change formula yields
\begin{equation}\label{prescription-conformal}
    \frac{e^{-2P(v)}(\R(h)-\R(g))}{2(d-1)\chi^2}
    =P''(v)\frac{|\nabla v|_g^2}{\chi^2}
    +4P'(v)|\nabla\rho|_g^2+O(\varepsilon),
\end{equation}
where the $O(\varepsilon)$ error is uniform in $P$ and extends smoothly by zero across $\partial B_1$. Using $P''\geq0$, $1\leq P'\leq2$ and $1\leq e^{2P(v)}\leq e^{4v}$, we obtain from \eqref{prescription-conformal} that
\[
    \R(h)-\R(g)\geq 2(d-1)P''(v)|\nabla v|_g^2
    +\chi^2\big(8(d-1)|\nabla\rho|_g^2-C\varepsilon\big),
\]
for some $C>0$ independent of $P$. Because $\min_{\overline B_1\setminus B_a}|\nabla\rho|_g>0$ and $\R(g)\geq c$, we can take $\varepsilon$ sufficiently small to ensure that
\begin{align*}
    \min_{\overline B_a}\R(h)
    &\geq\min_{\overline B_a}\R(g)-C\varepsilon
    >c+\min_B f,
\end{align*}
and
\begin{align*}
    \R(h)-c
    &>2(d-1)P''(v)|\nabla v|_g^2\geq0
    \qquad\text{on }B_1\setminus B_a.
\end{align*}
As $v$ is constant on $\partial B_a$ and $\min_{\partial B_a}|\nabla v|_g>0$, we can choose $P''$ so that
\[
    \min_{\partial B_a}(\R(h)-c)
    >2(d-1)P''(v|_{\partial B_a})\min_{\partial B_a}|\nabla v|_g^2
    >\max_B f.
\]
By continuity, $\R(h)>c+\max_B f$ on $\overline B_b\setminus B_a$ for some $a<b<1$, as in \zcref{fig:prescription2}.
\begin{figure}[H]
\centering
\definecolor{curveblue}{RGB}{8,87,136}
\definecolor{curvered}{RGB}{183,68,28}
\begin{tikzpicture}[x=2.42cm,y=1.27cm,font=\small,inner sep=0pt]

\begin{scope}
  \node[right,curveblue] at (-.49,1.78) {$\R(h)-c$};
  \fill[curveblue!10] (-.64,-.605) rectangle (-.523,1.51);
  \fill[curveblue!10] (.523,-.605) rectangle (.64,1.51);
  \foreach \x in {-.64,-.523,.523,.64}
    \draw[gray,dotted] (\x,-.64) -- (\x,1.51);
  \node at (.50,-.76) {$a$};
  \node at (.665,-.76) {$b$};
  \draw[curvered,dotted] (-.76,.9) -- (.76,.9);
  \node[curvered] at (0,1.08) {$\max_B f$};
  \draw[curveblue,very thick] (-1,0) -- (-.736,0)
    .. controls (-.645,.02) and (-.69,1.43) .. (-.523,1.43)
    .. controls (-.426,1.43) and (-.472,.117) .. (-.342,.117)
    .. controls (-.231,.117) and (-.181,.262) .. (0,.262)
    .. controls (.181,.262) and (.231,.117) .. (.342,.117)
    .. controls (.472,.117) and (.426,1.43) .. (.523,1.43)
    .. controls (.69,1.43) and (.645,.02) .. (.736,0) -- (1,0);
  \node at (0,-1.14) {$\R(h)-c>\max_B f$ on $B_b\setminus\overline B_a$};
\end{scope}
 \begin{scope}
    \draw[curveblue,very thick] (-.78,1.78) -- (-.55,1.78);
    \draw[curvered,thick,dashed] (.37,1.78) -- (.61,1.78);
    \node[right,curvered] at (.67,1.78) {$f$};
    \draw[gray,thin] (-1.04,0) -- (1.04,0);
    \foreach \x in {-1,0,1}{
      \draw[gray,dotted] (\x,0) -- (\x,-.64);
      \node at (\x,-.76) {$\x$};
    }
    \draw[curvered,thick,dashed] (-1,0) -- (-.635,0)
    .. controls (-.55,0) and (-.556,.77) .. (-.422,.77)
    .. controls (-.276,.77) and (-.295,-.52) .. (-.114,-.52)
    .. controls (.111,-.52) and (.101,.90) .. (.304,.90)
    .. controls (.49,.90) and (.48,0) .. (.591,0) -- (1,0);
  \end{scope}
\end{tikzpicture}
\caption{Conformal change}
\label{fig:prescription2}
\end{figure}

\smallskip
\noindent\textit{Rearrangement.} Near a minimum point of $f$ in $B_1$, we have $f<\min_{\overline B_a}(\R(h)-c)$. Moving this point to the origin and reparametrizing in the radial direction, we obtain a diffeomorphism $\Phi$, compactly supported in $B_1$, such that
\[
    \max_{\Phi^{-1}(\overline B_a)}f<\min_{\overline B_a}(\R(h)-c),
    \qquad \Phi(\mathrm{supp}(f))\Subset B_b.
\]
Since $\R(g_0)\equiv c$ on $B$, it follows that throughout $B_1$ (see \zcref{fig:prescription3}), we have
\begin{align*}
    \R(\Phi^*h)(x)-\R(g_0)(x)
    &=(\R(h)-c)(\Phi(x))\\
    &>
    \begin{cases}
        \max_{\Phi^{-1}(\overline B_a)}f & \text{if }\Phi(x)\in\overline B_a,\\
        \max_B f & \text{if }\Phi(x)\in B_b\setminus\overline B_a,\\
        0 & \text{if }\Phi(x)\in B_1\setminus B_b,
    \end{cases}\\
    &\geq f(x).
\end{align*} 
\begin{figure}[H]
\centering
\definecolor{curveblue}{RGB}{8,87,136}
\definecolor{curvered}{RGB}{183,68,28}
\begin{tikzpicture}[x=2.42cm,y=1.27cm,font=\small,inner sep=0pt]

\begin{scope}
  \node[right,curveblue] at (-.49,1.78) {$\R(\Phi^*h)-c$};
  \fill[curveblue!10] (-1,0) -- (-.91,0)
    .. controls (-.844,0) and (-.772,.086) .. (-.725,.262)
    .. controls (-.68,.431) and (-.724,1.43) .. (-.464,1.43)
    .. controls (-.191,1.43) and (-.234,.117) .. (-.186,.117)
    .. controls (-.163,.117) and (-.146,.262) .. (-.114,.262)
    .. controls (-.082,.262) and (-.055,.117) .. (-.035,.117)
    .. controls (.028,.117) and (-.047,1.43) .. (.307,1.43)
    .. controls (.696,1.43) and (.68,.431) .. (.725,.262)
    .. controls (.772,.086) and (.844,0) .. (.91,0) -- (1,0)
    -- (.591,0)
    .. controls (.48,0) and (.49,.90) .. (.304,.90)
    .. controls (.101,.90) and (.111,-.52) .. (-.114,-.52)
    .. controls (-.295,-.52) and (-.276,.77) .. (-.422,.77)
    .. controls (-.556,.77) and (-.55,0) .. (-.635,0) -- cycle;
  \draw[curveblue,very thick] (-1,0) -- (-.91,0)
    .. controls (-.844,0) and (-.772,.086) .. (-.725,.262)
    .. controls (-.68,.431) and (-.724,1.43) .. (-.464,1.43)
    .. controls (-.191,1.43) and (-.234,.117) .. (-.186,.117)
    .. controls (-.163,.117) and (-.146,.262) .. (-.114,.262)
    .. controls (-.082,.262) and (-.055,.117) .. (-.035,.117)
    .. controls (.028,.117) and (-.047,1.43) .. (.307,1.43)
    .. controls (.696,1.43) and (.68,.431) .. (.725,.262)
    .. controls (.772,.086) and (.844,0) .. (.91,0) -- (1,0);
  \draw[<->,curveblue] (.192,.741) -- (.192,1.335);
  \node[right,curveblue,font=\footnotesize] at (.239,1.118) {$q$};
  \node at (0,-1.14) {$\R(\Phi^*h)-c-f=q\geq0,\quad q\in C_c^\infty(B)$};
\end{scope}
 \begin{scope}
    \draw[curveblue,very thick] (-.78,1.78) -- (-.55,1.78);
    \draw[curvered,thick,dashed] (.37,1.78) -- (.61,1.78);
    \node[right,curvered] at (.67,1.78) {$f$};
    \draw[gray,thin] (-1.04,0) -- (1.04,0);
    \foreach \x in {-1,0,1}{
      \draw[gray,dotted] (\x,0) -- (\x,-.64);
      \node at (\x,-.76) {$\x$};
    }
    \draw[curvered,thick,dashed] (-1,0) -- (-.635,0)
    .. controls (-.55,0) and (-.556,.77) .. (-.422,.77)
    .. controls (-.276,.77) and (-.295,-.52) .. (-.114,-.52)
    .. controls (.111,-.52) and (.101,.90) .. (.304,.90)
    .. controls (.49,.90) and (.48,0) .. (.591,0) -- (1,0);
  \end{scope}
\end{tikzpicture}
\caption{Rearrangement}
\label{fig:prescription3}
\end{figure}

Moreover, near $\partial B_1$ we have $\Phi=\mathrm{Id}$, $\R(g)=c$, and $f=0$, so~\eqref{prescription-conformal} implies that
\[
    H\vcentcolon=\frac{\R(\Phi^*h)-c-f}{\chi^2}\in C^\infty(\overline B_1),\qquad
    H|_{\partial B_1}=8(d-1)|\nabla\rho|_g^2>0.
\]
Extending $H$ smoothly and positively to all of $M$, we conclude by applying \zcref{thm:local} to $\Phi^*h$ on $B_{1/2}\Subset B_2$ with $\kappa=\R(\Phi^*h)-H$, which yields a metric $\widehat g$ satisfying
\[
    \R(\widehat g)=\R(\Phi^*h)-\chi^2H=\R(g_0)+f,\qquad
    \widehat g=g_0\quad\text{on }M\setminus B_2,\qedhere
\]
which concludes the proof of the lemma.
\end{proof}

Finally, we deduce \zcref{thm:KW} from \zcref{lemma claim}. We distinguish two cases:
\begin{itemize}
    \item If \eqref{prescription} is solvable for some nonzero $f_0\geq0$, the corresponding metric $g$ satisfies
    \[
        \R(g)=c+f_0\geq c,\qquad \max_B(\R(g)-c)=\max_B f_0>0 \geq \min_B f
    \]
    for every $f\in C_c^\infty(B)$. Hence \eqref{prescription-reduction} is verified for every $f\in C_c^\infty(B)$ and \zcref{lemma claim} implies the solvability of \eqref{prescription} for any $f\in C_c^\infty(B)$, i.e.~(i) in \zcref{thm:KW}.
    \item Otherwise, \eqref{prescription} is solvable only if $f\equiv0$ or $\min_B f<0$, and it remains to prove that, conversely, \eqref{prescription} is indeed solvable if $f\equiv0$ or $\min_B f<0$. The case $f\equiv0$ is trivial (take $\wh{g}=g_0$), while if $\min_B f<0$ then
    \[
        \R(g_0)=c,\qquad \max_B(\R(g_0)-c)=0>\min_B f,
    \]
    that is \eqref{prescription-reduction} is trivially verified for $g=g_0$ and \zcref{lemma claim} implies the solvability of \eqref{prescription} for this particular $f$, i.e.~(ii) in \zcref{thm:KW}.
\end{itemize}
This concludes the proof of \zcref{thm:KW}.

\bibliographystyle{alpha}
\bibliography{ref}

@article{touati:review,
     author = {Arthur Touati},
     title = {Burnett{\textquoteright}s conjecture in general relativity},
     journal = {Comptes Rendus. M\'ecanique},
     pages = {455--476},
     year = {2025},
     publisher = {Acad\'emie des sciences, Paris},
     volume = {353},
     doi = {10.5802/crmeca.288},
     language = {en},
}

@article{CEM,
 author = {Corvino, Justin and Eichmair, Michael and Miao, Pengzi},
 title = {Deformation of scalar curvature and volume},
 fjournal = {Mathematische Annalen},
 journal = {Math. Ann.},
 volume = {357},
 pages = {551--584},
 year = {2013},
 doi = {10.1007/s00208-013-0903-8},
 url = {https://arxiv.org/abs/1211.6168}
}

@article{corvino,
 author = {Corvino, Justin},
 title = {Scalar curvature deformation and a gluing construction for the {Einstein} constraint equations},
 fjournal = {Communications in Mathematical Physics},
 journal = {Commun. Math. Phys.},
 issn = {0010-3616},
 volume = {214},
 number = {1},
 pages = {137--189},
 year = {2000},
 language = {English},
 doi = {10.1007/PL00005533},
 zbMATH = {1631907},
 Zbl = {1031.53064}
}

@article{bamler,
 author = {Bamler, Richard H.},
 title = {A {Ricci} flow proof of a result by {Gromov} on lower bounds for scalar curvature},
 fjournal = {Mathematical Research Letters},
 journal = {Math. Res. Lett.},
 issn = {1073-2780},
 volume = {23},
 number = {2},
 pages = {325--337},
 year = {2016},
 language = {English},
 doi = {10.4310/MRL.2016.v23.n2.a2},
 zbMATH = {6609371},
 Zbl = {1373.53043}
}

@article{nash,
 author = {Nash, John},
 title = {{{\(C^1\)}} isometric imbeddings},
 fjournal = {Annals of Mathematics. Second Series},
 journal = {Ann. of Math. (2)},
 issn = {0003-486X},
 volume = {60},
 pages = {383--396},
 year = {1954},
 language = {English},
 doi = {10.2307/1969840},
 zbMATH = {3093832},
 Zbl = {0058.37703}
}

@article{CB69,
	author = {Choquet-Bruhat, Yvonne},
	journal = {Communications in Mathematical Physics},
	number = {1},
	pages = {16--35},
	title = {Construction de solutions radiatives approch{\'e}es des equations d'{E}instein},
	volume = {12},
	year = {1969}}

@book{CB:book,
 author = {Choquet-Bruhat, Yvonne},
 title = {General relativity and the {Einstein} equations.},
 fseries = {Oxford Mathematical Monographs},
 series = {Oxford Math. Monogr.},
 isbn = {978-0-19-923072-3},
 year = {2009},
 publisher = {Oxford: Oxford University Press},
 language = {English},
 zbMATH = {5382453},
 Zbl = {1157.83002}
}

@article{Lohkamp95,
 author = {Lohkamp, Joachim},
 title = {Curvature {{\(h\)}}-principles},
 fjournal = {Annals of Mathematics. Second Series},
 journal = {Ann. of Math. (2)},
 issn = {0003-486X},
 volume = {142},
 number = {3},
 pages = {457--498},
 year = {1995},
 language = {English},
 doi = {10.2307/2118552},
 zbMATH = {837029},
 Zbl = {0909.58005}
}

@misc{HuneauLuk:vlasov,
 author = {C{\'e}cile Huneau and Jonathan Luk},
 title = {High-frequency backreaction for the {Einstein} equations under {$\mathbb U(1)$} symmetry: from {Einstein}-dust to {Einstein}-{Vlasov}},
 year = {2025},
 howpublished = {Preprint, {arXiv}:2506.21779 [gr-qc] (2025)},
 url = {https://arxiv.org/abs/2506.21779},
 arXiv = {arXiv:2506.21779}
}

@article{HuneauLuk:review,
 author = {Huneau, C{\'e}cile and Luk, Jonathan},
 title = {High-frequency solutions to the {Einstein} equations},
 fjournal = {Classical and Quantum Gravity},
 journal = {Classical Quantum Gravity},
 issn = {0264-9381},
 volume = {41},
 number = {14},
 pages = {48},
 note = {Id/No 143002},
 year = {2024},
 language = {English},
 doi = {10.1088/1361-6382/ad5487},
 zbMATH = {7879915},
 Zbl = {1552.83012}
}

@article{foote,
 author = {Foote, Robert L.},
 title = {Regularity of the distance function},
 fjournal = {Proceedings of the American Mathematical Society},
 journal = {Proc. Am. Math. Soc.},
 issn = {0002-9939},
 volume = {92},
 pages = {153--155},
 year = {1984},
 language = {English},
 doi = {10.2307/2045171},
 zbMATH = {3838833},
 Zbl = {0528.53005}
}

@article{gromov,
 author = {Gromov, Misha},
 title = {Dirac and {Plateau} billiards in domains with corners},
 fjournal = {Central European Journal of Mathematics},
 journal = {Cent. Eur. J. Math.},
 issn = {1895-1074},
 volume = {12},
 number = {8},
 pages = {1109--1156},
 year = {2014},
 language = {English},
 doi = {10.2478/s11533-013-0399-1},
 zbMATH = {6310170},
 Zbl = {1315.53027}
}

@article{lohkamp99,
 author = {Lohkamp, Joachim},
 title = {Scalar curvature and hammocks},
 fjournal = {Mathematische Annalen},
 journal = {Math. Ann.},
 issn = {0025-5831},
 volume = {313},
 number = {3},
 pages = {385--407},
 year = {1999},
 language = {English},
 doi = {10.1007/s002080050266},
 zbMATH = {1295406},
 Zbl = {0943.53024}
}

@misc{mélanie,
 author = {Fatine Aliouane and Ludovic Rifford and M{\'e}lanie Theilli{\`e}re},
 title = {Almost prescribing scalar curvature by mixed convex integration},
 year = {2025},
 howpublished = {Preprint, {arXiv}:2505.08384},
 url = {https://arxiv.org/abs/2505.08384},
 arXiv = {arXiv:2505.08384}
}

@misc{jingbo,
 author = {Jingbo Wan},
 title = {Scalar {Curvature} {Flexibility} in the {Riemannian} {Burnett} {Compactness} {Class}},
 year = {2026},
 howpublished = {Preprint, {arXiv}:2608.08707},
 url = {https://arxiv.org/abs/2608.08707},
 arXiv = {arXiv:2608.08707}
}

@article{burnett,
 author = {Burnett, Gregory A.},
 title = {The high-frequency limit in general relativity},
 fjournal = {Journal of Mathematical Physics},
 journal = {J. Math. Phys.},
 issn = {0022-2488},
 volume = {30},
 number = {1},
 pages = {90--96},
 year = {1989},
 language = {English},
 doi = {10.1063/1.528594},
 zbMATH = {4086482},
 Zbl = {0664.53041}
}

@article{touati:dusts,
 author = {Touati, Arthur},
 title = {The reverse {Burnett} conjecture for null dusts},
 fjournal = {Annals of PDE},
 journal = {Ann. PDE},
 issn = {2524-5317},
 volume = {11},
 number = {2},
 pages = {90},
 note = {Id/No 22},
 year = {2025},
 language = {English},
 doi = {10.1007/s40818-025-00213-3},
 zbMATH = {8084257},
 Zbl = {1572.35255}
}

@article{touati:constraint,
 author = {Touati, Arthur},
 title = {High-frequency solutions to the constraint equations},
 fjournal = {Communications in Mathematical Physics},
 journal = {Commun. Math. Phys.},
 issn = {0010-3616},
 volume = {402},
 number = {1},
 pages = {97--140},
 year = {2023},
 language = {English},
 doi = {10.1007/s00220-023-04715-8},
 zbMATH = {7719650},
 Zbl = {1529.83015}
}

@article{touati:one-dust,
 author = {Touati, Arthur},
 title = {Geometric optics approximation for the {Einstein} vacuum equations},
 fjournal = {Communications in Mathematical Physics},
 journal = {Commun. Math. Phys.},
 issn = {0010-3616},
 volume = {402},
 number = {3},
 pages = {3109--3200},
 year = {2023},
 language = {English},
 doi = {10.1007/s00220-023-04790-x},
 zbMATH = {7732086},
 Zbl = {1552.83020}
}

@article{delellis,
 author = {De Lellis, Camillo and Sz{\'e}kelyhidi, L{\'a}szl{\'o}},
 title = {High dimensionality and {{\(h\)}}-principle in {PDE}},
 fjournal = {Bulletin of the American Mathematical Society. New Series},
 journal = {Bull. Am. Math. Soc., New Ser.},
 issn = {0273-0979},
 volume = {54},
 number = {2},
 pages = {247--282},
 year = {2017},
 language = {English},
 doi = {10.1090/bull/1549},
 zbMATH = {6694440},
 Zbl = {1366.35120}
}

@article{fischer,
 author = {Fischer, Arthur E. and Marsden, Jerrold E.},
 title = {Deformations of the scalar curvature},
 fjournal = {Duke Mathematical Journal},
 journal = {Duke Math. J.},
 issn = {0012-7094},
 volume = {42},
 pages = {519--547},
 year = {1975},
 language = {English},
 doi = {10.1215/S0012-7094-75-04249-0},
 zbMATH = {3525889},
 Zbl = {0336.53032}
}

@article{corvino-schoen,
 author = {Corvino, Justin and Schoen, Richard M.},
 title = {On the asymptotics for the vacuum {Einstein} constraint equations},
 fjournal = {Journal of Differential Geometry},
 journal = {J. Differ. Geom.},
 issn = {0022-040X},
 volume = {73},
 number = {2},
 pages = {185--217},
 year = {2006},
 language = {English},
 doi = {10.4310/jdg/1146169910},
 zbMATH = {5043028},
 Zbl = {1122.58016}
}

@book{chrusciel-delay,
 author = {Chru{\'s}ciel, Piotr and Delay, Erwann},
 title = {On mapping properties of the general relativistic constraints operator in weighted function spaces, with applications},
 fseries = {M{\'e}moires de la Soci{\'e}t{\'e} Math{\'e}matique de France. Nouvelle S{\'e}rie},
 series = {M{\'e}m. Soc. Math. Fr., Nouv. S{\'e}r.},
 issn = {0249-633X},
 volume = {94},
 year = {2003},
 publisher = {Soci{\'e}t{\'e} Math{\'e}matique de France (SMF), Paris},
 language = {English},
 doi = {10.24033/msmf.407},
 zbMATH = {2096345},
 Zbl = {1058.83007}
}

@misc{czimek,
 author = {Stefan Czimek and Igor Rodnianski},
 title = {Obstruction-free gluing for the {Einstein} equations},
 year = {2022},
 howpublished = {Preprint, {arXiv}:2210.09663},
 url = {https://arxiv.org/abs/2210.09663},
 arXiv = {arXiv:2210.09663}
}

@article{BMN,
 author = {Brendle, Simon and Marques, Fernando C. and Neves, Andr{\'e}},
 title = {Deformations of the hemisphere that increase scalar curvature},
 fjournal = {Inventiones Mathematicae},
 journal = {Invent. Math.},
 volume = {185},
 pages = {175--197},
 year = {2011},
 language = {English}
}

@article{Bre,
 author = {Brendle, Simon},
 title = {Rigidity phenomena involving scalar curvature},
 fjournal = {Surveys in Differential Geometry},
 journal = {Surv. Differ. Geom.},
 volume = {17},
 pages = {179--202},
 year = {2012},
 language = {English}
}

@article{SY,
 author = {Schoen, Richard and Yau, Shing-Tung},
 title = {On the proof of the positive mass conjecture in general relativity},
 fjournal = {Communications in Mathematical Physics},
 journal = {Comm. Math. Phys.},
 volume = {65},
 pages = {45--76},
 year = {1979},
 language = {English}
}

@article{Witten,
 author = {Witten, Edward},
 title = {A new proof of the positive energy theorem},
 fjournal = {Communications in Mathematical Physics},
 journal = {Comm. Math. Phys.},
 volume = {80},
 pages = {381--402},
 year = {1981},
 language = {English}
}

@article{MinOo,
 author = {Min-Oo, Maung},
 title = {Scalar curvature rigidity of asymptotically hyperbolic spin manifolds},
 fjournal = {Mathematische Annalen},
 journal = {Math. Ann.},
 volume = {285},
 pages = {527--539},
 year = {1989},
 language = {English}
}

@article{KWAnn,
 author = {Kazdan, Jerry L. and Warner, Frank W.},
 title = {Existence and conformal deformation of metrics with prescribed {Gaussian} and scalar curvatures},
 fjournal = {Annals of Mathematics. Second Series},
 journal = {Ann. of Math. (2)},
 volume = {101},
 pages = {317--331},
 year = {1975},
 language = {English}
}

@article{KWJDG,
 author = {Kazdan, Jerry L. and Warner, F. W.},
 title = {Scalar curvature and conformal deformation of {R}iemannian structure},
 fjournal = {Journal of Differential Geometry},
 journal = {J. Differential Geom.},
 volume = {10},
 number = {1},
 pages = {113--134},
 year = {1975},
 language = {English}
}

@misc{KazdanLectures,
 author = {Kazdan, Jerry L.},
 title = {Applications of Partial Differential Equations to Problems in Geometry},
 note = {Lecture notes, preliminary revised version, \url{https://www2.math.upenn.edu/~kazdan/japan/japan.pdf}},
 year = {1993},
 language = {English}
}

@misc{ChenMa,
 author = {Chen, Hongyu and Ma, Li},
 title = {Scalar-flat metrics, scalar-flat approximation with prescribed microlocal defects, and {ADM} masses},
 year = {2026},
 note = {arXiv:2612.33388 [math.DG]},
 eprint = {2612.33388},
 archivePrefix = {arXiv},
 primaryClass = {math.DG},
 doi = {10.48550/arXiv.2612.33388},
 language = {English}
}

@misc{GrosseSlides,
 author = {Gro{\ss}e, Nadine},
 title = {Large curvature on open manifolds},
 howpublished = {Lecture slides, Leipzig, December 7, 2012},
 note = {Joint work with Marc Nardmann. \url{https://home.mathematik.uni-freiburg.de/ngrosse/research/talk_gt_le_2012.pdf}},
 year = {2012},
 language = {English}
}

\end{document}